\documentclass[a4paper,10pt,reqno]{amsart}
\usepackage[english]{babel}
\usepackage{amsmath,amssymb}
\usepackage[T1]{fontenc}
\usepackage[utf8]{inputenc}
\usepackage{lmodern}
\usepackage{mathrsfs}
\usepackage{xcolor}
\usepackage[expansion=false]{microtype}
\definecolor{DarkRed}{RGB}{173,0,0}
\definecolor{LightRed}{RGB}{201,0,0}
\usepackage[colorlinks=true,linkcolor=DarkRed,urlcolor=LightRed,citecolor=LightRed]{hyperref}
\hypersetup{pdfpagemode=UseNone,pdfstartview=FitH}

\newtheorem{thm}{Theorem}[section]
\newtheorem{Lemma}[thm]{Lemma}
\newtheorem{Proposition}[thm]{Proposition}
\newtheorem{Corollary}[thm]{Corollary}
\theoremstyle{definition}
\newtheorem{Remark}[thm]{Remark}
\newtheorem{Definition}[thm]{Definition}

\makeatletter
\let\c@equation\c@thm
\makeatother
\renewcommand{\theequation}{\thethm}

\newcommand{\eqnumber}[1]{\refstepcounter{equation}\label{#1}\eqno(\theequation)}

\newcommand{\PP}{\mathbb P}
\newcommand{\ZZ}{\mathbb Z}
\newcommand{\QQ}{\mathbb Q}
\newcommand{\RR}{\mathbb R}
\newcommand{\OO}{\mathcal O}
\newcommand{\kk}{\Bbbk}
\DeclareMathOperator{\Nef}{Nef}
\DeclareMathOperator{\Amp}{Amp}
\DeclareMathOperator{\Eff}{Eff}
\DeclareMathOperator{\Mov}{Mov}
\DeclareMathOperator{\PGL}{PGL}
\DeclareMathOperator{\Hom}{Hom}
\DeclareMathOperator{\Mat}{Mat}
\DeclareMathOperator{\Supp}{Supp}
\DeclareMathOperator{\Pic}{Pic}
\DeclareMathOperator{\Cl}{Cl}
\DeclareMathOperator{\Cox}{Cox}
\DeclareMathOperator{\Spec}{Spec}
\DeclareMathOperator{\Gr}{Gr}
\DeclareMathOperator{\rk}{rk}
\DeclareMathOperator{\ord}{ord}
\DeclareMathOperator{\Aut}{Aut}
\DeclareMathOperator{\lct}{lct}
\DeclareMathOperator{\Tot}{Tot}
\DeclareMathOperator{\pr}{pr}
\DeclareMathOperator{\codim}{codim}
\DeclareMathOperator{\coeff}{coeff}
\DeclareMathOperator{\WDiv}{WDiv}
\DeclareMathOperator{\Coll}{Coll}
\DeclareMathOperator{\im}{im}
\newcommand{\NI}{\mathrm{NI}}
\newcommand{\LL}{\mathbb L}
\begin{document}
\title{Finite generation of Cox rings of Kontsevich spaces of rational quartics}
\author[Alex Massarenti]{Alex Massarenti}
\address{Dipartimento di Matematica e Informatica, Universit\`a di Ferrara, Via Machiavelli 30, 44121 Ferrara, Italy}
\email{msslxa@unife.it}
\date{\today}
\begin{abstract}
We prove that the Cox ring of the Kontsevich moduli space $\overline M_{0,0}(\PP^r,4)$ is finitely generated for every $r\ge1$. More precisely, these spaces are of Fano type; that is, they are Mori dream spaces and their total coordinate spaces have log terminal singularities.
\end{abstract}
\maketitle
\tableofcontents

\section*{Introduction}
The Cox ring of a normal projective variety packages the section rings of all divisor classes into a single multigraded algebra. When the divisor class group is finitely generated, finite generation of this total coordinate algebra is the algebraic mechanism behind the Mori dream space property and the associated finite chamber decomposition coming from variation of GIT \cite{HK,ADHL}. A normal projective $\QQ$-factorial variety is of Fano type precisely when its Cox ring is finitely generated and the spectrum of the Cox ring has log terminal singularities \cite[Theorem~1.1]{GOST}. Thus finite generation and singularities of Cox rings provide an algebraic way of controlling the birational geometry of a variety.

In this paper we study this finite-generation problem for the Kontsevich spaces
$
X_{r,d}=\overline M_{0,0}(\PP^r,d)
$
of genus-zero stable maps, and the corresponding stacks $\mathcal{X}_{r,d}$. These spaces compactify the spaces of rational curves by allowing nodal sources and multiple covers, and they play a fundamental role in enumerative geometry and Gromov--Witten theory \cite{FP}. Their canonical class was computed by Pandharipande \cite{Pan}; the effective and nef cones were investigated by Coskun, Harris, and Starr \cite{CHSEffective,CHSample}, and the resulting birational models by Chen and Coskun \cite{CCC}. In particular, Chen and Coskun asked whether $X_{d,d}$ is a Mori dream space \cite[Question~3.21]{CCC}, that is, in this setting, whether its Cox ring is finitely generated.

The cases $d=2,3$ are well understood. The space $X_{2,2}$ is the space of complete conics, isomorphic to the blowup of $\PP^5$ along the Veronese surface parametrizing double lines. More generally, $X_{r,2}$ is described by complete singular quadrics: for $r\ge2$, it is the blowup of the third secant variety of the quadratic Veronese variety along the Veronese variety itself \cite{CCM}. These spaces are spherical and of Fano type for every $r\ge1$; more precisely, they are Fano for $1\le r\le6$, weak Fano for $r=7$, and of Fano type with non-nef anticanonical class for $r\ge8$ \cite[Section~4]{CCM}. For $d=3$, Chen ran Mori's program for the space $X_{3,3}$ of twisted cubics and related it to the Hilbert and Chow compactifications \cite{ChenTwisted}; see also \cite{CCC} and, for Grassmannian targets, \cite{CCGrass}. The space $X_{r,3}$ is Fano for $1\le r\le4$, and the methods of the present paper show that $X_{r,3}$ is of Fano type, hence a Mori dream space, for every $r\ge1$; see Remark~\ref{rem-low-degree}.

Degree four is the first case that is not covered by these results. For $r\ge2$, the incidence class $H$ and the boundary classes $\Delta_{1,3}$ and $\Delta_{2,2}$ form a basis of the rational Picard group, so the Picard number is three; several effective divisor classes and contractions are known \cite{CCC}, but these computations do not determine the Cox ring. Moreover, $-K_{X_{r,4}}$ is not nef for any $r\ge1$; see Proposition~\ref{prop-quartic-numerics}. Our first result answers the finite-generation question in degree four and, at the same time, controls the singularities of the total coordinate space.

\begingroup
\renewcommand{\thethm}{A}
\begin{thm}\label{thm-introduction-main}
For every $r\ge1$, the Cox ring $\Cox\bigl(\overline M_{0,0}(\PP^r,4)\bigr)$ is finitely generated and its spectrum has log terminal singularities. More precisely, $\overline M_{0,0}(\PP^r,4)$ is of Fano type; in particular, it is a Mori dream space.
\end{thm}
\endgroup

The proof separates two algebraic mechanisms from the birational input needed in degree four. The first is a determinantal local structure valid in every degree and target dimension. If $f:C\to\PP^r=\PP(V)$ is a stable map of degree $d$ and $L=f^*\OO_{\PP^r}(1)$, then $H^1(C,L)=0$ and $h^0(C,L)=d+1$. After deforming the pair $(C,L)$ and trivializing the pushforward of $L$, the section homomorphism
$$
V^*\longrightarrow H^0(C,L)
$$
is represented on a smooth presentation by the tautological $(d+1)\times(r+1)$ matrix. The parameters smoothing the nodes of $C$ occur in an independent factor. This gives the following general statement.

\begingroup
\renewcommand{\thethm}{B}
\begin{thm}\label{thm-introduction-determinantal}
Let $r,d\ge1$. Smooth-locally on $\mathcal X_{r,d}=\overline{\mathcal M}_{0,0}(\PP^r,d)$, there is a presentation by an open subset
$$
U\subset S\times\Mat_{(d+1)\times(r+1)}
$$
such that the nodal boundary is defined by coordinate parameters on $S$, while the locus of maps whose section homomorphism has rank at most $k$ is defined by the $(k+1)\times(k+1)$ minors in the matrix factor. The complete-collineation blowups of the determinantal rank loci give a simultaneous normal crossings resolution of the rank stratification and of the nodal boundary. In the square case $r=d\ge2$, if $\mathcal D_{\mathrm{deg}}$ is the determinant divisor, then
$$
\left(\mathcal X_{d,d},\mathcal D_{\mathrm{deg}}+\sum_i b_i\Delta_{i,d-i}\right)
$$
is plt for all rational numbers $0\le b_i<1$, and replacing the coefficient of $\mathcal D_{\mathrm{deg}}$ by any rational number $0\le c<1$ gives a klt pair.
\end{thm}
\endgroup

The second mechanism is invariant-theoretic. For $r\ge d$, every degree-$d$ stable map to $\PP^r$ has image contained in a $d$-plane. The space $Z_{r,d}$ parametrizing a map together with a $d$-plane containing its image is an associated bundle over $\Gr(d+1,r+1)$ with fiber $X_{d,d}$, and it is a good quotient of an invariant open subset of
$$
\PP\bigl(\Hom(\kk^{d+1},\kk^{r+1})\bigr)\times X_{d,d}
$$
by $\PGL_{d+1}$. The theorem on reductive quotients of Mori dream spaces and their Cox rings \cite[Theorem~6]{BGLM} then yields the following target-reduction principle.

\begingroup
\renewcommand{\thethm}{C}
\begin{thm}\label{thm-introduction-target}
Let $r\ge d\ge1$. If $X_{d,d}$ is a Mori dream space, then $X_{r,d}$ is a Mori dream space, and hence its Cox ring is finitely generated. If $X_{d,d}$ is of Fano type, then $X_{r,d}$ is of Fano type; consequently, the spectrum of its Cox ring has log terminal singularities.
\end{thm}
\endgroup

It remains to supply the degree-four base cases. The birational input of the paper is the construction of log Fano boundaries with prescribed support in target dimensions at most four.

\begingroup
\renewcommand{\thethm}{D}
\begin{thm}\label{thm-introduction-base}
The variety $\overline M_{0,0}(\PP^r,4)$ is of Fano type for $1\le r\le4$.
\end{thm}
\endgroup

We briefly indicate the main points. Set $X_r=X_{r,4}$, $\Delta_1=\Delta_{1,3}$, $\Delta_2=\Delta_{2,2}$, and denote by $H$ and $T$ the incidence and tangency divisors. The nef cone of $X_r$ is generated by $H$, $T$, and $P=H+\Delta_1+4\Delta_2$ for $r\ge2$, and by $T$ and $P$ for $r=1$. In terms of these generators the anticanonical class is $-K_{X_r}=(r-1)H+\frac{5-r}{2}T-\frac14P$. For $r=1,2$, the boundary $\frac23\Delta_1$ gives a log Fano pair. For $r=3$, a small perturbation by the divisor $\NI_3$ of non-embedded quartics yields a log Fano boundary $\frac12\Delta_1+\varepsilon \NI_3$.

For $r=4$, let $D$ be the divisor parametrizing maps whose images do not span $\PP^4$. On the matrix presentation of Theorem~\ref{thm-introduction-determinantal}, $D$ is the determinant hypersurface $\{\det=0\}$. The complete-collineation resolution is the successive blowup of the strict transforms of the rank loci. If $E_k$ is the exceptional divisor lying over the rank-$k$ stratum and $h=5-k\ge2$, then the center has codimension $h^2$, the determinant has order $h$ along it, and the log discrepancy of $E_k$ with respect to the pair $(\Mat_{5\times5},c\{\det=0\})$ is
$$
a\bigl(E_k;\Mat_{5\times5},c\{\det=0\}\bigr)=h^2-ch.
$$
The nodal parameters have order zero along these exceptional divisors. This is the algebraic reason why the determinant divisor and the nodal boundary can be treated simultaneously.

Fix $p\in\PP^4$ and project from $p$ to $\PP^3$. Let $N_p$ be the closure of the pullback of $\NI_3$. The divisor $N_p$ does not contain $D$, and a small plt perturbation shows that $(\mathcal X_4,D+\frac12\Delta_1+tN_p)$ is plt for every sufficiently small rational number $t>0$. Fix such a $t$ with $t<1$ and, for a rational number $0<\varepsilon<t/4$, set
$$
B_4=(1-t+\varepsilon)D+tN_p+\left(\frac12-\varepsilon\right)\Delta_1.
$$
Decreasing the coefficients of $D$ and $\Delta_1$ makes the pair klt, and the numerical computation gives
$$
-(K_{X_4}+B_4)=\left(\frac52-t-2\varepsilon\right)H+\frac{5\varepsilon}{2}T+\left(\frac t8-\frac\varepsilon2\right)P.
$$
All coefficients are positive, hence the log anticanonical divisor is ample. The klt property descends from the stack to the coarse space since the locus of maps with nontrivial stabilizer has codimension at least two. This proves Theorem~\ref{thm-introduction-base}; Theorem~\ref{thm-introduction-target} then propagates the result from $r=4$ to every $r>4$. Finally, the characterization of Fano type by Cox-ring singularities \cite[Theorem~1.1]{GOST} gives the stronger algebraic conclusions in Theorem~\ref{thm-introduction-main}.

\subsection*{Organization of the paper}
Section~\ref{s01} recalls the divisor theory of Kontsevich spaces and the Cox-ring characterization of Fano type. Section~\ref{sec-smooth-presentation} develops the universal section matrix, the determinantal rank stratification, and its simultaneous complete-collineation resolution with the nodal boundary; it proves Theorem~\ref{thm-introduction-determinantal}. Section~\ref{sec-p1} constructs the log Fano boundaries for quartics in target dimensions at most four, proving Theorem~\ref{thm-introduction-base}. Section~\ref{sec-target-reduction} interprets target extension through reductive good quotients and proves Theorems~\ref{thm-introduction-target} and~\ref{thm-introduction-main}.

\subsection*{Acknowledgments}
The author is a member of the Gruppo Nazionale per le Strutture Algebriche, Geometriche e le loro Applicazioni of the Istituto Nazionale di Alta Matematica ``F. Severi'' (GNSAGA-INdAM).

\section{Cox rings and Kontsevich spaces}\label{s01}
Throughout the paper we work over an algebraically closed field $\kk$ of characteristic zero. We write $\PP(V)$ for the space of one-dimensional subspaces of a vector space $V$. Divisor-class calculations use rational coefficients, and cones use real coefficients. Cox rings are graded by integral divisor class groups, with torsion retained. The symbols $\Eff$ and $\Mov$ denote the closed effective and closed movable cones. A rational divisor is semiample if a positive integral multiple is Cartier and base-point-free.

\subsection*{Kontsevich spaces}
Let $r,d\ge1$. A genus-zero stable map of degree $d$ to $\PP^r$ is a morphism $f:C\to\PP^r$, where $C$ is a connected projective nodal curve of arithmetic genus zero, $\deg f^*\OO_{\PP^r}(1)=d$, and $\Aut(C,f)=\{\varphi\in\Aut(C)\mid f\circ\varphi=f\}$ is finite. That is, every component contracted by $f$ meets the remaining components in at least three points. Write $\mathcal X_{r,d}=\overline{\mathcal M}_{0,0}(\PP^r,d)$ and $X_{r,d}=\overline M_{0,0}(\PP^r,d)$ for the stack and the coarse moduli space of genus-zero stable maps of degree $d$ to $\PP^r$, and let $\pi_{r,d}:\mathcal X_{r,d}\to X_{r,d}$ be the coarse-moduli morphism.

\begin{Proposition}\label{prop-basic-kontsevich-properties}
The stack $\mathcal X_{r,d}$ is a proper smooth irreducible Deligne--Mumford stack of dimension $(r+1)(d+1)-4$. Its coarse space $X_{r,d}$ is a normal irreducible unirational projective variety with finite quotient singularities; in particular, it is $\QQ$-factorial. Moreover, $\Cl(X_{r,d})$ is finitely generated and $\Pic(X_{r,d})_{\QQ}=N^1(X_{r,d})_{\QQ}$.
\end{Proposition}
\begin{proof}
The stack $\mathcal X_{r,d}$ is a proper Deligne--Mumford stack with projective coarse space \cite[Theorem~1]{FP}. Since $\PP^r$ is convex, $\mathcal X_{r,d}$ is smooth and the complement of the open substack $\mathcal X_{r,d}^{\circ}$ of maps with smooth source is a divisor \cite[Theorems~2 and~3]{FP}; see also Lemma~\ref{lem-boundary-snc} below, whose proof is independent of the present one. Hence $\mathcal X_{r,d}^{\circ}$ is dense. Writing $\PP^r=\PP(V)$, the stack $\mathcal X_{r,d}^{\circ}$ is the quotient by $\PGL_2$ of the nonempty open subset of $\PP\bigl(\Hom(V^*,H^0(\PP^1,\OO_{\PP^1}(d)))\bigr)$ parametrizing $(r+1)$-tuples of forms of degree $d$ without common zeros. Therefore $\mathcal X_{r,d}$ is irreducible of dimension $(r+1)(d+1)-1-3$, and its coarse space is irreducible and unirational. Locally in the \'{e}tale topology, $X_{r,d}$ is the quotient of a smooth scheme by a finite group; such a quotient is normal and $\QQ$-factorial.

Let $\mu:X'\to X_{r,d}$ be a resolution of singularities. Since $X'$ is smooth, projective, and unirational, $H^0(X',\Omega^1_{X'})=0$; hence $H^1(X',\OO_{X'})=0$ and $\Pic(X')$, being equal to the N\'eron--Severi group of $X'$, is finitely generated. The pushforward $\mu_*:\Pic(X')=\Cl(X')\to\Cl(X_{r,d})$ is surjective, so $\Cl(X_{r,d})$ is finitely generated. Finally, if a Cartier divisor $D$ on $X_{r,d}$ is numerically trivial, then $\mu^*D$ is numerically trivial, hence a torsion element of $\Pic(X')$; thus $m\mu^*D\sim0$ for some $m>0$, and $mD=\mu_*(m\mu^*D)\sim0$.
\end{proof}

The stack carries the universal curve $\rho:\mathcal C_{r,d}\to\mathcal X_{r,d}$ and the universal map $F:\mathcal C_{r,d}\to\PP^r$. The fiber of $\rho$ over $[f:C\to\PP^r]$ is $C$, and $F$ restricts to $f$ on this fiber. The group $\PGL_{r+1}$ acts on $\mathcal X_{r,d}$ and on $\mathcal C_{r,d}$, and $F$ is equivariant. Since the action on $\PP^r$ is transitive, all fibers of $F$ are isomorphic and $F$ is flat by generic flatness. In fact $\mathcal C_{r,d}\simeq\overline{\mathcal M}_{0,1}(\PP^r,d)$ is smooth and irreducible, by the same arguments as for $\mathcal X_{r,d}$, and $F$, which is the evaluation map, is smooth: the differential of every orbit map already surjects onto the tangent space of $\PP^r$.

Pullback induces an isomorphism $\pi_{r,d}^*:\Pic(X_{r,d})_{\QQ}\to\Pic(\mathcal X_{r,d})_{\QQ}$. Indeed, a sufficiently divisible tensor power of a line bundle on the stack has trivial stabilizer action on every fiber and descends to the coarse space; injectivity follows from $\pi_{r,d*}\OO_{\mathcal X_{r,d}}=\OO_{X_{r,d}}$ and the projection formula. We identify the two rational Picard groups by this isomorphism. When discussing effective divisors, a divisor specified on the stack corresponds to the effective rational divisor on the coarse space with that pullback.

When the generic stabilizer is trivial, let $E$ run through the prime branch divisors on the coarse space and let $e_E$ be the corresponding ramification index. Then $K_{\mathcal X_{r,d}}=\pi_{r,d}^*\bigl(K_{X_{r,d}}+\sum_E(1-1/e_E)E\bigr)$. Thus the canonical classes agree in the absence of divisorial ramification. For $r,d\ge2$, this is the case except for $(r,d)=(2,2)$: away from that case the locus of maps with nontrivial automorphisms has codimension at least two \cite[Section~1]{CCC}. We verify the absence of divisorial stabilizers for every quartic target, including $r=1$, in Lemma~\ref{lem-quartic-no-div-stab}. Set $m=\lfloor d/2\rfloor$.

\subsubsection*{Boundary and incidence divisors}
For $1\le i\le m$, let $\Delta_{i,d-i}\subset\mathcal X_{r,d}$ be the closure, with its reduced structure, of the locus of maps whose source has exactly two components, of degrees $i$ and $d-i$. It is an irreducible divisor. Indeed, it is the image of the gluing morphism defined on $\overline{\mathcal M}_{0,1}(\PP^r,i)\times_{\PP^r}\overline{\mathcal M}_{0,1}(\PP^r,d-i)$, and this fiber product is irreducible: each factor is irreducible and its evaluation map is $\PGL_{r+1}$-equivariant, so the factor is the bundle over $\PP^r$ associated with the fiber of the evaluation map over a point $p$ and with the stabilizer of $p$; this stabilizer is connected, hence preserves every irreducible component of the fiber, so that the fiber is irreducible, and the fiber product is the bundle associated with the product of the two fibers. The class of $\Delta_{i,d-i}$ on the coarse space is understood with the normalization specified above. Set $\Delta=\sum_{i=1}^m\Delta_{i,d-i}$ and $\Delta_{\mathrm{wt}}=\sum_{i=1}^m \frac{i(d-i)}{d}\Delta_{i,d-i}$. The boundary is a normal crossings divisor on suitable smooth charts; see Lemma~\ref{lem-boundary-snc}. Both sides of every node have positive total degree, since an entirely contracted subtree attached at one node would have a terminal component violating stability. If the nodes of a source curve have smoothing parameters $q_1,\ldots,q_s$, its local equation is $q_1\cdots q_s=0$, and the branch $q_j=0$ belongs to $\Delta_{i,d-i}$ when the normalization at the $j$th node separates the curve into two parts of total degrees $i$ and $d-i$.

Let $r\ge2$, let $h$ be the hyperplane class of $\PP^r$, and let $\Gamma\subset\PP^r$ be a linear subspace of codimension two. The closed substack $F^{-1}(\Gamma)\subset\mathcal C_{r,d}$ is irreducible of codimension two, by flatness of $F$ and by the argument used above for the boundary divisors, and $\rho$ maps it birationally onto the locus $H_\Gamma$ of maps whose image meets $\Gamma$, since for a general point $(C,x,f)$ of $F^{-1}(\Gamma)$ the scheme $f^{-1}(\Gamma)$ is the reduced point $x$. Indeed, this is an open condition on the irreducible stack $F^{-1}(\Gamma)$, since the restriction of $\rho$ to $F^{-1}(\Gamma)$ is proper, and it holds when $f$ maps $\PP^1$ birationally onto a curve meeting $\Gamma$ at a single point, which is a smooth point of the curve whose tangent line is not contained in $\Gamma$. Hence $H_\Gamma$ is a prime divisor and $[H_\Gamma]=\rho_*F^*(h^2)$ for every $\Gamma$. This class is the incidence class $H$; compare \cite[Theorem~1.1]{CCC}. It is base-point-free \cite[Section~2 and Lemma~4.1]{CHSample}, and it is the pullback of the incidence polarization under the morphism assigning to a stable map its image cycle, with multiplicities \cite[Theorem~1.4]{CCC}. When $r=1$, we set $H=0$.

\subsubsection*{The tangency divisor}
For $d\ge2$, fix a general hyperplane $\Pi\subset\PP^r$. The tangency divisor $T$ is the closure of the locus of maps with smooth source for which $f^*\Pi$ has a multiple point. Its class \cite[Lemma~2.3.1]{PanQ}, \cite[Section~2]{CHSample}, \cite[Theorem~1.1]{CCC} is
$$
T=\frac{d-1}{d}H+\Delta_{\mathrm{wt}}.
\eqnumber{eq-general-tangency}
$$
The divisor $T$ is base-point-free \cite[Section~2 and Lemma~4.1]{CHSample}. In these references formula \eqref{eq-general-tangency} is stated for $r\ge2$; the case $r=1$, in which $H=0$, follows from the case $r=2$ by the restriction argument given after \eqref{eq-general-picard} below.

\subsubsection*{Divisors induced by symmetric pointed curves}
For $d\ge3$, set $Y_d=\overline M_{0,d}/S_d$ and let $\eta_d:\overline M_{0,d}\to Y_d$ be the quotient map. For $2\le i\le m$, denote by $\widetilde\Delta_i$ the rational divisor class on $Y_d$ whose pullback under $\eta_d$ is the sum of the boundary divisors of $\overline M_{0,d}$ indexed by the unordered partitions of the markings into subsets of sizes $i$ and $d-i$, each counted once. This is a normalized rational class, not necessarily the class of the reduced image divisor. Then $\Pic(Y_d)_{\QQ}=\bigoplus_{i=2}^m\QQ\widetilde\Delta_i$; for $d=3$, the quotient is a point and this group is zero. Indeed, $\eta_d^*$ identifies $\Pic(Y_d)_{\QQ}$ with $\Pic(\overline M_{0,d})^{S_d}_{\QQ}$, which is spanned by the $m-1$ classes $\eta_d^*\widetilde\Delta_i$ \cite[Notation~2.4]{CHSample} and has dimension $m-1$ by \cite[Theorem~2.3]{CHSample} and \eqref{eq-general-picard} below.

For a general hyperplane $\Pi$, stabilizing the source curve marked by the unordered inverse image $f^*\Pi=p_1+\cdots+p_d$ defines a rational map $\Phi_\Pi:X_{r,d}\dashrightarrow Y_d$. The splitting construction of \cite[Section~3]{CHSample} extends its pullback to an injective linear map $v:\Pic(Y_d)_{\QQ}\to\Pic(X_{r,d})_{\QQ}$ independent of $\Pi$; it is defined for every $r\ge1$ \cite[Theorem~1.1 and Hypothesis~2.1]{CHSample}. For $d\ge4$ and $\vartheta=\sum_{i=2}^m c_i\widetilde\Delta_i$, one has \cite[proof of Proposition~4.2]{CHSample}, \cite[Section~3]{CCC}
$$
\begin{aligned}
v(\vartheta)&=\frac{c_2}{2}T+\sum_{i=2}^m c_i\Delta_{i,d-i}\\
&=\frac{d-1}{2d}c_2H+\frac{d-1}{2d}c_2\Delta_{1,d-1}
+\frac{2(d-1)}d c_2\Delta_{2,d-2}
+\sum_{i=3}^m\left(c_i+\frac{i(d-i)}{2d}c_2\right)\Delta_{i,d-i}.
\end{aligned}
\eqnumber{eq-general-v}
$$
For $r=1$ the term involving $H$ is omitted. The term $c_2T/2$ accounts for the collision of two points of the hyperplane section $f^*\Pi$: the class $\widetilde\Delta_2$ is one half of the class of the reduced branch divisor of $\eta_d$ along which two markings collide, the tangency divisor is the pullback of that branch divisor with multiplicity one, and near a general point of $\Delta_{2,d-2}$ the map $\Phi_\Pi$ lifts locally to $\overline M_{0,d}$.

\subsubsection*{Projection and the degenerate-image divisor}
We record the behavior under linear projection, including the codimension of its indeterminacy locus.

\begin{Lemma}\label{lem-projection-bundle}
Let $r>r'\ge1$, and choose a linear projection $\pr:\PP^r\dashrightarrow\PP^{r'}$ with center $\Lambda\simeq\PP^{r-r'-1}$. Let $\mathcal U\subset\mathcal X_{r,d}$ be the open substack of maps whose images avoid $\Lambda$. Composition with $\pr$ identifies $\mathcal U$ with the total space of a vector bundle of rank $(r-r')(d+1)$ over $\mathcal X_{r',d}$. The complement of $\mathcal U$ has codimension at least $r'$. If $r'\ge2$, the induced rational map on coarse spaces is defined in codimension one and the pullback of divisor classes preserves the classes $H$ and $\Delta_{i,d-i}$.
\end{Lemma}
\begin{proof}
Write $\PP^r=\PP(V_0\oplus V_1)$ with $\dim V_0=r'+1$, $\dim V_1=r-r'$, and $\Lambda=\PP(V_1)$. The fiber of the projection over $[\ell]\in\PP(V_0)$ consists of the graphs of the linear maps $\ell\to V_1$. Hence $\PP^r\setminus\Lambda\simeq\Tot\bigl(\OO_{\PP^{r'}}(1)^{\oplus(r-r')}\bigr)$, and $\pr^*\OO_{\PP^{r'}}(1)=\OO_{\PP^r}(1)|_{\PP^r\setminus\Lambda}$. A lift of a stable map $g:C\to\PP^{r'}$ to $\PP^r\setminus\Lambda$ is therefore an arbitrary section of $(g^*\OO_{\PP^{r'}}(1))^{\oplus(r-r')}$. Moreover, composition with the projection preserves the degree of the map on every component, hence also the set of contracted components and stability; conversely, every lift of a stable map is stable.

Let $\rho':\mathcal C_{r',d}\to\mathcal X_{r',d}$ and $F':\mathcal C_{r',d}\to\PP^{r'}$ be the universal curve and map. By Lemma~\ref{lem-h1} below, whose proof is independent of the present section, $H^1(C,g^*\OO(1))=0$ and $h^0(C,g^*\OO(1))=d+1$ for every geometric fiber. Cohomology and base change give a locally free sheaf $\mathcal E=\rho'_*F'^*\OO_{\PP^{r'}}(1)$ of rank $d+1$, whose formation commutes with arbitrary base change. The description of lifts is functorial in families and yields $\mathcal U\simeq\Tot(\mathcal E^{\oplus(r-r')})$ over $\mathcal X_{r',d}$, proving the first assertion.

The complement of $\mathcal U$ is $\rho(F^{-1}(\Lambda))$. Since $F$ is flat and $\Lambda$ has codimension $r'+1$, the closed substack $F^{-1}(\Lambda)\subset\mathcal C_{r,d}$ has dimension $\dim\mathcal X_{r,d}+1-(r'+1)=\dim\mathcal X_{r,d}-r'$. Therefore $\codim(\mathcal X_{r,d}\setminus\mathcal U)\ge r'$. The same bound holds on coarse spaces.

Assume now $r'\ge2$, so that the complement of $\mathcal U$ has codimension at least two. The morphism $\mathcal U\to\mathcal X_{r',d}$ is smooth, the universal curve over $\mathcal U$ is the pullback of $\mathcal C_{r',d}$, and the degrees on the components of the source curves are unchanged. Hence each boundary divisor $\Delta_{i,d-i}$ of $\mathcal X_{r',d}$ pulls back, with multiplicity one, to $\Delta_{i,d-i}\cap\mathcal U$. Moreover, the restriction of $F^*\OO_{\PP^r}(1)$ to the universal curve over $\mathcal U$ is the pullback of $F'^*\OO_{\PP^{r'}}(1)$. Since the incidence classes are $\rho_*F^*(h^2)$ and $\rho'_*F'^*(h'^2)$, where $h'$ is the hyperplane class of $\PP^{r'}$, flat base change shows that the incidence class of $\mathcal X_{r',d}$ pulls back to $H|_{\mathcal U}$. Geometrically, a codimension-two linear subspace $\Gamma'\subset\PP^{r'}$ pulls back to the codimension-two linear subspace of $\PP^r$ spanned by $\Gamma'$ and $\Lambda$. Normality and $\QQ$-factoriality extend these divisor-class identities uniquely across the complement of $\mathcal U$.
\end{proof}

Assume $d\ge2$. On $\mathcal X_{d,d}$ let $\mathcal D_{\mathrm{deg}}$ be the reduced divisor of maps whose images do not span $\PP^d$, and normalize $D_{\mathrm{deg}}$ on $X_{d,d}$ by $\pi_{d,d}^*D_{\mathrm{deg}}=\mathcal D_{\mathrm{deg}}$. For $d\ge3$, this is the reduced coarse divisor. For $d=2$, it is one half of the reduced coarse divisor; see the discussion of $X_{2,2}$ below. When $r>d$, define $D_{\mathrm{deg}}$ by pullback under a general projection to $\PP^d$, using Lemma~\ref{lem-projection-bundle}. With this convention, \cite[Lemma~2.1]{CHSEffective} gives (see also \cite[Theorem~1.1]{CCC})
$$
D_{\mathrm{deg}}=\frac1{2d}\left((d+1)H-\sum_{i=1}^m i(d-i)\Delta_{i,d-i}\right)
=\frac{d+1}{2d}H-\frac12\Delta_{\mathrm{wt}}.
\eqnumber{eq-general-Ddeg}
$$
For $2\le r<d$, the locus of maps with nonspanning image has codimension $d-r+1$ and is not a divisor; this follows from the matrix presentation in Section~\ref{sec-smooth-presentation}. For $r=1$, it is empty. The degree-one case is excluded from this definition of $D_{\mathrm{deg}}$.

\subsubsection*{The rational Picard group and the effective cone}
For $d\ge2$, the rational Picard group has the basis
$$
\Pic(X_{r,d})_{\QQ}=N^1(X_{r,d})_{\QQ}
=\begin{cases}
\displaystyle\bigoplus_{i=1}^m\QQ\Delta_{i,d-i},&r=1,\\[4pt]
\displaystyle\QQ H\oplus\bigoplus_{i=1}^m\QQ\Delta_{i,d-i},&r\ge2.
\end{cases}
\eqnumber{eq-general-picard}
$$
For $r\ge2$, the displayed classes generate by \cite[Proposition~1]{PanQ} and are linearly independent \cite[Section~1]{CHSEffective}; see also \cite[Section~1]{CCC} and, for $d\ge3$, \cite[Theorem~2.3 and Proposition~4.2]{CHSample}. The case $r=1$ follows from the case $r=2$, as in the proof of \cite[Proposition~4.2]{CHSample}. Indeed, let $\Lambda\in\PP^2$ be a point. By Lemma~\ref{lem-projection-bundle}, $\mathcal U=\mathcal X_{2,d}\setminus H_\Lambda$ is the total space of a vector bundle over $\mathcal X_{1,d}$, with projection $\mathfrak p:\mathcal U\to\mathcal X_{1,d}$. Thus $\mathfrak p^*$ is an isomorphism of rational Picard groups, while $\Pic(\mathcal U)_{\QQ}=\Pic(\mathcal X_{2,d})_{\QQ}/\QQ H$ since $H_\Lambda$ is a prime divisor. Moreover, $\mathfrak p^*$ maps each boundary class to the restriction of the corresponding boundary class, and the tangency class to the restriction of $T$, a point $\Pi'\in\PP^1$ being pulled back to the line through $\Pi'$ and $\Lambda$. This proves \eqref{eq-general-picard} and \eqref{eq-general-tangency} for $r=1$. Thus the Picard number is $m$ for $r=1$ and $m+1$ for $r\ge2$. For $d=1$ and $r\ge2$, one has $X_{r,1}\simeq\Gr(2,r+1)$ and $\Pic(X_{r,1})_{\QQ}=\QQ H$; the space $X_{1,1}$ is a point.

For $d\ge2$ and $r\ge2$, projection identifies the divisor bases and gives inclusions $\Eff(X_{r,d})\subseteq\Eff(X_{r+1,d})$. These are equalities for $r\ge d$, and in that range
$$
\Eff(X_{r,d})=\left\langle D_{\mathrm{deg}},\Delta_{1,d-1},\ldots,\Delta_{m,d-m}\right\rangle.
\eqnumber{eq-general-effective-cone}
$$
This is \cite[Proposition~1.3, Theorem~1.5, and Corollary~1.6]{CHSEffective}; see also \cite[Section~1]{CCC}. The cone is simplicial: its generators are linearly independent by \eqref{eq-general-Ddeg} and \eqref{eq-general-picard}. Consequently, every displayed ray, including each boundary ray, is extremal.

\subsubsection*{The nef and ample cones}
The nef and ample cones admit a uniform description in terms of $Y_d$. For $d\ge4$ and $D=aH+\sum_{i=1}^m b_i\Delta_{i,d-i}$, set
$$
x=a-b_1,\qquad y=\frac{4b_1-b_2}{2},\qquad \Theta(D)=\sum_{i=2}^m\left(b_i-\frac{i(d-i)}{d-1}b_1\right)\widetilde\Delta_i.
$$
Terms involving $a$, $x$, or $H$ are omitted when $r=1$.

\begin{Proposition}\label{prop-general-nef-ample}
Assume $d\ge4$ and let $D$, $x$, $y$, and $\Theta(D)$ be as above.
\begin{enumerate}
\item[(i)] The class $D$ has the decomposition
$$
D=xH+yT+v(\Theta(D)),
\eqnumber{eq-general-nef-decomposition}
$$
and this is the unique way of writing $D$ as a combination of $H$, $T$, and an element of the image of $v$.
\item[(ii)] The class $D$ is nef if and only if $x\ge0$, $y\ge0$, and $\Theta(D)\in\Nef(Y_d)$. It is ample if and only if $x>0$, $y>0$, and $\Theta(D)\in\Amp(Y_d)$.
\item[(iii)] If $D$ is rational, then $D$ is semiample if and only if $x\ge0$, $y\ge0$, and $\Theta(D)$ is semiample.
\end{enumerate}
In particular, $\Nef(X_{r,d})=\RR_{\ge0}H+\RR_{\ge0}T+v(\Nef(Y_d))$ and $\Amp(X_{r,d})=\RR_{>0}H+\RR_{>0}T+v(\Amp(Y_d))$, omitting the $H$-summand when $r=1$.
\end{Proposition}
\begin{proof}
Write $\Theta(D)=\sum_{i=2}^m c_i\widetilde\Delta_i$. By \eqref{eq-general-v}, the right-hand side of \eqref{eq-general-nef-decomposition} equals $xH+(y+c_2/2)T+\sum_{i=2}^m c_i\Delta_{i,d-i}$, and $y+c_2/2=db_1/(d-1)$. By \eqref{eq-general-tangency}, the coefficient of $H$ is $x+b_1=a$, the coefficient of $\Delta_{1,d-1}$ is $b_1$, and the coefficient of $\Delta_{i,d-i}$, for $i\ge2$, is $\frac{i(d-i)}{d-1}b_1+c_i=b_i$. This proves \eqref{eq-general-nef-decomposition}. In particular, the classes $H$, $T$, $v(\widetilde\Delta_2),\ldots,v(\widetilde\Delta_m)$, with $H$ omitted for $r=1$, span the rational Picard group; by \eqref{eq-general-picard} their number equals its dimension, so they form a basis. This gives uniqueness.

For (ii) and (iii) we use the test families of \cite[Section~2]{CHSample}. Fix $p\in\PP^r$. Attach $d$ tails of degree one to a contracted stable $d$-pointed curve, mapping all tails isomorphically onto the same line through $p$, with the attaching points mapped to $p$. Varying the pointed curve and the line gives a morphism $\alpha:\overline M_{0,d}\times\PP^{r-1}\to X_{r,d}$. Write $\alpha_1^*$ and $\alpha_2^*$ for the pullbacks obtained by fixing a point of the second and of the first factor, respectively. Furthermore, let $\gamma:\PP^1\to X_{r,d}$ be the following family: two copies of a fixed line meet at a moving point, and a fixed map of degree $d-2$ is attached at a fixed point of the second copy; at the collision of the two attaching points, a contracted component with three special points is inserted. By \cite[Theorem~2.3]{CHSample}, which holds for every $r\ge1$ \cite[Hypothesis~2.1]{CHSample}, the homomorphism $(\alpha_1^*,\alpha_2^*,\gamma^*)$ from $\Pic(X_{r,d})_{\QQ}$ to $\Pic(\overline M_{0,d})^{S_d}_{\QQ}\times\Pic(\PP^{r-1})_{\QQ}\times\Pic(\PP^1)_{\QQ}$ is an isomorphism, and it identifies the nef, ample, and semiample cones with the products of the corresponding cones of the factors. By \cite[Proposition~2.5, Lemma~3.5, and Lemma~4.1]{CHSample},
$$
\begin{aligned}
\alpha_1^*H&=\alpha_1^*T=0,&\alpha_1^*v(\vartheta)&=\eta_d^*\vartheta,\\
\alpha_2^*H&=\OO_{\PP^{r-1}}(d),&\alpha_2^*T&=\alpha_2^*v(\vartheta)=0,\\
\gamma^*T&=\OO_{\PP^1}(2),&\gamma^*H&=\gamma^*v(\vartheta)=0.
\end{aligned}
$$
Hence \eqref{eq-general-nef-decomposition} is mapped to $\bigl(\eta_d^*\Theta(D),\OO_{\PP^{r-1}}(dx),\OO_{\PP^1}(2y)\bigr)$. Since $\eta_d$ is a finite surjective morphism of normal projective varieties, a class $\vartheta$ on $Y_d$ is nef, ample, or semiample if and only if $\eta_d^*\vartheta$ is. This proves (ii) and (iii), and the final assertion follows from (i) and (ii).

For the reader's convenience we indicate how these pullbacks can be verified in the basis of \eqref{eq-general-picard}. Let $\psi_j$ be the first Chern class of the cotangent line bundle at the $j$th marking of $\overline M_{0,d}$. The image of $\alpha$ lies in the intersection of $d$ branches of $\Delta_{1,d-1}$; the normal bundle of the $j$th branch is the tensor product of the tangent lines of the two components at the corresponding node. Hence $\alpha_1^*\Delta_{1,d-1}=-\sum_{j=1}^d\psi_j$ and $\alpha_2^*\Delta_{1,d-1}=\OO_{\PP^{r-1}}(-d)$, while $\alpha_1^*\Delta_{i,d-i}=\eta_d^*\widetilde\Delta_i$ and $\alpha_2^*\Delta_{i,d-i}=0$ for $i\ge2$. The identity $\sum_j\psi_j=\sum_{i=2}^m\frac{i(d-i)}{d-1}\eta_d^*\widetilde\Delta_i$ gives $\alpha_1^*D=\eta_d^*\Theta(D)$, and $\alpha_2^*D=\OO_{\PP^{r-1}}(d(a-b_1))$. For $\gamma$, the total space of the family is obtained by gluing surfaces along sections. The node joining the two copies of the line persists along the family and belongs to $\Delta_{1,d-1}$; its normal bundle has degree $2+1$, the diagonal having self-intersection $2$ on one side and $2-1$ on the other side after the blowup of the collision point. The node joining the second line to the map of degree $d-2$ persists and belongs to $\Delta_{2,d-2}$; its normal bundle has degree $0+(-1)$. The node created at the collision point appears transversely and belongs to $\Delta_{1,d-1}$. Therefore $\gamma^*H=0$, $\deg\gamma^*\Delta_{1,d-1}=4$, $\deg\gamma^*\Delta_{2,d-2}=-1$, the remaining boundary divisors pull back to zero, and $\deg\gamma^*D=4b_1-b_2=2y$, in agreement with \eqref{eq-general-nef-decomposition}.
\end{proof}

For $d=3$, the symmetric factor is absent and \cite[Theorem~2.3 and Proposition~2.5]{CHSample} give, with $\alpha_2^*\Delta_{1,2}=\OO_{\PP^{r-1}}(-3)$ and $\gamma^*\Delta_{1,2}=\OO_{\PP^1}(3)$, that a class $aH+b_1\Delta_{1,2}$ is nef if and only if $b_1\ge0$ and $a\ge b_1$, and ample if and only if both inequalities are strict; for $r=1$, omit the inequality involving $a$. The nef rays are $H$ and $T$ for $r\ge2$, and $T$ for $r=1$, and these rays are semiample. For $d=2$ and $r\ge2$, the nef cone is again generated by the semiample classes $H$ and $T$ \cite[Remark~5.1]{CHSample}, \cite[Section~3]{CCC}. For $d=1$, the Grassmannian description gives the nef ray $H$ and the ample ray $\RR_{>0}H$ when $r\ge2$. Proposition~\ref{prop-general-nef-ample} reduces the cone problem in higher degree to the quotient $Y_d$ of the space of pointed curves; it does not assert an explicit determination of the cones of $Y_d$ in all degrees.

\subsubsection*{The canonical class}
With the convention $H=0$ for $r=1$, the canonical class of the stack is
$$
K_{\mathcal X_{r,d}}=-\frac{(r+1)(d+1)}{2d}H+\frac{r+1}{2}\Delta_{\mathrm{wt}}-2\Delta.
\eqnumber{eq-general-canonical}
$$
For $r\ge2$, this is Pandharipande's formula \cite{Pan}; see \cite[Theorem~1.1]{CCC}. For $r=1$ the formula is a special case of \cite[Theorem~1.1]{dJS}; it can also be deduced from the case $r=2$ as follows. Assume $d\ge2$. For $r\ge2$, the sheaf $\mathcal E_r=\rho_*F^*\OO_{\PP^r}(1)$ is locally free of rank $d+1$ on $\mathcal X_{r,d}$, and
$$
c_1(\mathcal E_r)=\frac{d+1}{2d}H-\frac12\Delta_{\mathrm{wt}}.
$$
Indeed, for $r=d$ the section homomorphism $V^*\otimes\OO\to\mathcal E_d$ is a homomorphism of vector bundles of rank $d+1$ whose determinant vanishes to order one along $\mathcal D_{\mathrm{deg}}$ and nowhere else, as shown in Section~\ref{sec-smooth-presentation}, so $c_1(\mathcal E_d)=[\mathcal D_{\mathrm{deg}}]$ is given by \eqref{eq-general-Ddeg}. Projection to any target of dimension at least two induces an isomorphism on rational Picard groups: the omitted locus has codimension at least two, so restriction is an isomorphism on the smooth stack, and pullback along the vector bundle of Lemma~\ref{lem-projection-bundle} is an isomorphism. Since the formation of $\mathcal E_r$ is compatible with these projections, which preserve $H$ and the boundary classes, the formula follows for every $r\ge2$. Now let $\mathfrak p:\mathcal U=\mathcal X_{2,d}\setminus H_\Lambda\to\mathcal X_{1,d}$ be as above. Since $\mathcal U$ is the total space of $\mathcal E_1=\rho'_*F'^*\OO_{\PP^1}(1)$ and $\mathfrak p^*\mathcal E_1=\mathcal E_2|_{\mathcal U}$, we get $\mathfrak p^*K_{\mathcal X_{1,d}}=\bigl(K_{\mathcal X_{2,d}}+c_1(\mathcal E_2)\bigr)|_{\mathcal U}=(\Delta_{\mathrm{wt}}-2\Delta)|_{\mathcal U}$, since $H|_{\mathcal U}=0$. As $\mathfrak p^*$ is an isomorphism of rational Picard groups compatible with the boundary classes, \eqref{eq-general-canonical} holds for $r=1$. Formula~\eqref{eq-general-canonical} computes the coarse canonical class only after the ramification correction has been checked.

For $r,d\ge2$ and $(r,d)\ne(2,2)$, the canonical classes of the stack and of the coarse space agree. If moreover $r\ge d$, then \eqref{eq-general-Ddeg} gives $-K_{X_{r,d}}=(r+1)D_{\mathrm{deg}}+2\Delta$, which lies in the interior of the cone \eqref{eq-general-effective-cone}. For the exceptional space $X_{2,2}$, set $\delta=\Delta_{1,1}$ and let $D_{\mathrm{red}}$ be the reduced coarse degenerate-image divisor. A general point of $D_{\mathrm{red}}$ corresponds to a double cover of a line. Its deck involution acts nontrivially on the normal direction to that divisor: in the basis $u^2,uv,v^2$ of the quadratic sections, the missing section $uv$ changes sign. Thus the ramification index is two and $D_{\mathrm{red}}=2D_{\mathrm{deg}}=(3H-\delta)/2$. Consequently, $K_{X_{2,2}}=K_{\mathcal X_{2,2}}-D_{\mathrm{deg}}=-3H-\delta$ and $-K_{X_{2,2}}=4D_{\mathrm{deg}}+2\delta$, again an interior effective class. For $d=1$, the Grassmannian formula is $-K_{X_{r,1}}=(r+1)H$ for $r\ge2$.

\subsubsection*{Local structure of the nodal boundary}
A smooth projective variety $Y$ is convex if $H^1(\PP^1,g^*T_Y)=0$ for every morphism $g:\PP^1\to Y$. Fix an effective curve class $\beta$ on $Y$ and consider the proper Deligne--Mumford stack $\mathcal M=\overline{\mathcal M}_{0,n}(Y,\beta)$ of $n$-pointed genus-zero stable maps of class $\beta$.

\begin{Lemma}\label{lem-boundary-snc}
Let $Y$ be smooth, projective, and convex. Then $\mathcal M$ is smooth. Near a stable map $x=[f:(C,p_1,\ldots,p_n)\to Y]$ with nodes $z_1,\ldots,z_s$, there is a smooth chart on which the locus of maps with singular source has equation $q_1\cdots q_s=0$, where the functions $q_j$ form part of a regular system of parameters. The universal curve has equation $u_jv_j=q_j$ near $z_j$. Each branch $q_j=0$ occurs with multiplicity one and is labeled by the two curve classes and by the partition of the markings obtained by normalization at the corresponding node.
\end{Lemma}
\begin{proof}
First, convexity gives the needed vanishing on every tree of rational curves. Let $g:\PP^1\to Y$ be a morphism. If $g^*T_Y=\bigoplus_a\OO_{\PP^1}(e_a)$ and some $e_a<0$, precomposing $g$ with a double cover would give a summand of degree at most $-2$ and nonzero $H^1$, contrary to convexity. Thus each $e_a\ge0$. Hence the restriction of $f^*T_Y$ to every component of $C$ is globally generated. The normalization sequence at a terminal component and the surjectivity of the evaluation of global sections there give $H^1(C,f^*T_Y)=0$ by induction on the number of components.

The stack $\mathfrak M_{0,n}$ of prestable genus-zero $n$-pointed curves is smooth, and the parameters smoothing the nodes of a given curve are part of a regular system of parameters on a smooth chart. The relative obstruction space of the forgetful morphism $\mathcal M\to\mathfrak M_{0,n}$ at $x$ is $H^1(C,f^*T_Y)=0$, so this morphism is smooth; in particular, $\mathcal M$ is smooth. Pulling back a local deformation chart for the source curve gives the asserted parameters and equations; compare \cite[Theorem~3]{FP}. Along $q_j=0$, the curve classes of the two partial normalizations and their sets of markings are locally constant. This gives the label of the branch, and its equation $q_j=0$ proves reducedness. The statement is local on suitable smooth charts; it does not require a global boundary component to be smooth at its self-intersections.
\end{proof}

\subsection*{Cox rings, pairs, Fano type, and Mori dream spaces}
The algebraic object central to the paper is the Cox ring. Let $Y$ be a normal variety with finitely generated class group and with only constant invertible global functions. With the usual character construction when $\Cl(Y)$ has torsion, its Cox ring is the $\Cl(Y)$-graded algebra
$$
\Cox(Y)=\bigoplus_{[D]\in\Cl(Y)}H^0\bigl(Y,\OO_Y(D)\bigr),
$$
where multiplication is defined using compatible representatives and character data; see \cite[Sections~1.4 and~1.6]{ADHL} and \cite[Section~2.3]{BGLM}. When $\Cl(Y)$ is free, this is the usual direct sum after choosing a subgroup of Weil divisors mapping isomorphically onto $\Cl(Y)$. Its affine spectrum, when $\Cox(Y)$ is finitely generated, is the total coordinate space. For a normal projective $\QQ$-factorial variety with finitely generated class group, finite generation of the Cox ring is equivalent to the Mori dream space property \cite[Proposition~2.9]{HK}; see Remark~\ref{rem-cox-conventions} for the comparison of the conventions. The assumption $\Pic(Y)_{\QQ}=N^1(Y)_{\QQ}$ made in \cite{HK} is automatic here: $\Pic^0(Y)$ is an abelian variety whose group of points is contained in the finitely generated group $\Cl(Y)$, hence it is trivial, and a suitable multiple of a numerically trivial line bundle lies in $\Pic^0(Y)$.

We recall the conventions on singularities of pairs from \cite[Section~2.3]{KM}. A pair $(Y,B)$ consists of a normal variety $Y$ and an effective rational divisor $B$ such that $K_Y+B$ is $\QQ$-Cartier. For a log resolution $\mu:Z\to Y$, define $B_Z$ by $K_Z+B_Z=\mu^*(K_Y+B)$ and $\mu_*B_Z=B$. The log discrepancy of a prime divisor $E$ on $Z$ is $a_{Y,B}(E)=1-\coeff_E(B_Z)$; it is independent of the model on which $E$ appears. The pair is log canonical (lc) if all log discrepancies are nonnegative, Kawamata log terminal (klt) if they are all positive, and purely log terminal (plt) if the coefficients of $B$ are at most one and all exceptional divisors over $Y$ have positive log discrepancy.

These definitions also apply to subpairs, where $B$ may have negative coefficients. A subpair is log smooth if $Y$ is smooth and the support of $B$ has simple normal crossings. A log smooth subpair is lc if and only if every coefficient is at most one, and klt if and only if every coefficient is less than one. It is plt if and only if all coefficients are at most one and no two components of coefficient one meet \cite[Corollary~2.31]{KM}. These criteria apply in particular to the possibly noneffective crepant boundary $B_Z$ on a log resolution, and the pair $(Y,B)$ is lc, klt, or plt if and only if $(Z,B_Z)$ is lc, klt, or, respectively, plt with all $\mu$-exceptional coefficients less than one \cite[Lemma~2.30]{KM}. Thus the criteria control all divisorial valuations, not only the components on the chosen resolution.

If $(Y,B)$ is klt and $M\ge0$ is $\QQ$-Cartier, set $\lct_{(Y,B)}(M)=\sup\{c\ge0\mid(Y,B+cM)\text{ is lc}\}$. This number is positive, with value $+\infty$ for $M=0$, and the pair $(Y,B+cM)$ is klt for every rational number $0\le c<\lct_{(Y,B)}(M)$. These facts follow by using one log resolution of $(Y,B+M)$: finitely many coefficients must remain below one, and the log smooth criterion controls the remaining valuations.

A projective pair $(Y,B)$ is log Fano if it is klt and $-(K_Y+B)$ is ample. A normal projective variety is of Fano type if it admits an effective rational boundary $B$ such that $(Y,B)$ is log Fano. A normal variety is of klt type if it admits an effective rational boundary $B$ such that $(Y,B)$ is klt; its canonical divisor need not itself be $\QQ$-Cartier. The conditions lc, klt, and plt extend to pairs on smooth Deligne--Mumford stacks by testing them on \'{e}tale charts; the same conditions result from testing on smooth charts. Indeed, these conditions are invariant under smooth base change and descend along smooth surjective morphisms.

\begin{Lemma}\label{lem-coarse-klt-descent}
Let $\mathcal Y$ be a smooth separated Deligne--Mumford stack of finite type over $\kk$, with coarse space $\pi:\mathcal Y\to Y$, and assume that the locus of points of $\mathcal Y$ with nontrivial stabilizer has codimension at least two. For an effective rational divisor $B_Y$ on $Y$, set $B_{\mathcal Y}=\pi^*B_Y$. Then $K_{\mathcal Y}+B_{\mathcal Y}=\pi^*(K_Y+B_Y)$. If $(\mathcal Y,B_{\mathcal Y})$ is klt, then $(Y,B_Y)$ is klt.
\end{Lemma}
\begin{proof}
The coarse space has finite quotient singularities, so it is $\QQ$-factorial and $K_Y+B_Y$ is $\QQ$-Cartier. The coarse morphism is an isomorphism over the generic points of the prime divisors of $Y$, which gives the equality of canonical divisors. By \cite[Theorem~3.2]{AOV}, \'{e}tale-locally on $Y$ the stack is of the form $[U/G]$, with $G$ a finite group and $U$ a scheme that is \'{e}tale over $\mathcal Y$, hence smooth. The quotient morphism $q:U\to U/G$ is finite and \'{e}tale in codimension one, and it satisfies $K_U+B_U=q^*(K_{U/G}+B_{U/G})$, where $B_U$ and $B_{U/G}$ denote the pullbacks of $B_{\mathcal Y}$ and $B_Y$. Since $(U,B_U)$ is klt by assumption, $(U/G,B_{U/G})$ is klt \cite[Proposition~5.20]{KM}. Finally, the klt property descends along \'{e}tale surjective morphisms, proving the claim.
\end{proof}

\begin{Definition}\label{def-mori-dream-space}
A normal projective $\QQ$-factorial variety $Y$ is a Mori dream space \cite[Definition~1.10]{HK} if $\Pic(Y)$ is finitely generated, $\Nef(Y)$ is generated by finitely many semiample classes, and there are finitely many small $\QQ$-factorial modifications $f_i:Y\dashrightarrow Y_i$ such that each $\Nef(Y_i)$ is generated by finitely many semiample classes and $\Mov(Y)=\bigcup_i f_i^*\Nef(Y_i)$. Here a small $\QQ$-factorial modification is a birational map to a normal projective $\QQ$-factorial variety that is an isomorphism in codimension one.
\end{Definition}

\begin{Proposition}\label{prop-fano-type-mds}
Let $Y$ be a normal projective $\QQ$-factorial variety with finitely generated class group. The following conditions are equivalent:
\begin{enumerate}
\item[(i)] $Y$ is of Fano type;
\item[(ii)] $Y$ is a Mori dream space and $\Spec\Cox(Y)$ is of klt type;
\item[(iii)] $Y$ is a Mori dream space and $\Spec\Cox(Y)$ has log terminal singularities.
\end{enumerate}
In particular, if $Y$ is of Fano type, then $\Cox(Y)$ is finitely generated.
\end{Proposition}
\begin{proof}
The equivalence of (i) and (ii) is \cite[Theorem~1.1]{GOST}, in the form recorded in \cite[Section~1.5]{BGLM} for the $\Cl(Y)$-graded Cox ring; the fact that varieties of Fano type are Mori dream spaces also follows from \cite[Corollary~1.3.2]{BCHM}. The equivalence of (ii) and (iii), and the compatibility of the conventions on Cox rings, are explained in Remark~\ref{rem-cox-conventions}. The last assertion follows from \cite[Proposition~2.9]{HK}.
\end{proof}

\begin{Remark}\label{rem-cox-conventions}
Let $Y$ be as in Proposition~\ref{prop-fano-type-mds}. In \cite{HK} and \cite{GOST} the Cox ring is the multisection ring $R_\Gamma=\bigoplus_{D\in\Gamma}H^0(Y,\OO_Y(D))$ of a finitely generated free group $\Gamma$ of divisors such that $\Gamma_{\QQ}\to\Cl(Y)_{\QQ}=\Pic(Y)_{\QQ}$ is an isomorphism, whereas here, as in \cite{ADHL} and \cite{BGLM}, $\Cox(Y)$ is graded by the full class group. Thus $\Gamma$ maps isomorphically onto a subgroup of finite index of $\Cl(Y)$, and, after compatible choices of character data, $R_\Gamma$ is the corresponding Veronese subalgebra of $\Cox(Y)$. Hence $R_\Gamma$ is finitely generated if and only if $\Cox(Y)$ is \cite[Section~1.1.2]{ADHL}, and in this case $\Spec R_\Gamma$ is the quotient of $\Spec\Cox(Y)$ by a finite subgroup of the characteristic quasi-torus $Q_Y=\Spec\kk[\Cl(Y)]$. This quotient morphism is \'{e}tale in codimension one. Indeed, the characteristic-space construction gives a $Q_Y$-invariant open subset of $\Spec\Cox(Y)$ whose complement has codimension at least two and on which $Q_Y$ acts freely: one takes the characteristic space over the smooth locus of $Y$; see \cite[Proposition~1.6.1.6 and Construction~1.6.3.1]{ADHL}. Every finite subgroup therefore acts freely in codimension one. The finite crepant-cover criterion \cite[Proposition~5.20]{KM}, together with averaging a klt boundary over the finite group, now shows that $\Spec R_\Gamma$ is of klt type if and only if $\Spec\Cox(Y)$ is. See also \cite[Lemma~7.2 and Section~7.3]{BGLM} for the comparison of the free-part and full-class-group conventions. With this comparison, the statement that a projective Mori dream space is of Fano type if and only if the spectrum of its Cox ring is of klt type is recorded in \cite[Section~1.5]{BGLM}.

Finally, assume that $\Cox(Y)$ is finitely generated and set $\overline Y=\Spec\Cox(Y)$ and $n=\dim\overline Y$. Then $\overline Y$ is of klt type if and only if it has log terminal singularities. Indeed, the function field of $\overline Y$ is generated by homogeneous elements, so there are homogeneous rational functions $f_1,\ldots,f_n$ forming a transcendence basis. In characteristic zero the rational top differential $df_1\wedge\cdots\wedge df_n$ is nonzero, and it is semi-invariant under $Q_Y$. Its divisor is therefore a $Q_Y$-invariant canonical divisor. The Cox ring is factorially $\Cl(Y)$-graded: every effective $Q_Y$-invariant Weil divisor on $\overline Y$ is the divisor of a homogeneous element \cite[Construction~1.6.3.1]{ADHL}. Applying this to the positive and negative parts of the canonical divisor shows that this divisor is principal. In particular, $K_{\overline Y}$ is Cartier. If $(\overline Y,B)$ is klt, then $B$ is $\QQ$-Cartier, and removing it only increases log discrepancies, so $\overline Y$ is log terminal. The same conclusion holds for $\Spec R_\Gamma$, by the finite crepant-cover criterion \cite[Proposition~5.20]{KM}; this is the form in which the statement appears in \cite[Theorem~1.1]{GOST}.
\end{Remark}

\section{Complete collineations and stable-map spaces}\label{sec-smooth-presentation}
Fix $r,d\ge1$ and write $\PP^r=\PP(V)$, where $\dim V=r+1$. For a stable map $f:C\to\PP(V)$, set $L=f^*\OO_{\PP(V)}(1)$. The source curve and the line bundle control the nodal degeneration, while the homomorphism $V^*\to H^0(C,L)$ controls the linear span of the image. We make this separation on smooth charts, rather than asserting a product description of the coarse moduli space.

\begin{Lemma}\label{lem-h1}
Let $C$ be a connected projective nodal curve of arithmetic genus zero, and let $L$ be a line bundle on $C$ of nonnegative degree on every irreducible component. Then $H^1(C,L)=0$ and $h^0(C,L)=\deg L+1$.
\end{Lemma}
\begin{proof}
For $C\simeq\PP^1$ the assertion is immediate. Otherwise, choose a terminal component $C_0\simeq\PP^1$, set $C'=\overline{C\setminus C_0}$, and let $p$ be the point $C'\cap C_0$. Gluing at $p$ gives the exact sequence $0\to L\to L|_{C'}\oplus L|_{C_0}\to L|_p\to0$. Induction on the number of components gives $H^1(C',L|_{C'})=0$, while $H^1(C_0,L|_{C_0})=0$ and $H^0(C_0,L|_{C_0})\to L|_p$ is surjective since $\deg L|_{C_0}\ge0$. Thus $H^1(C,L)=0$. The Riemann--Roch theorem on a nodal curve of arithmetic genus zero gives $h^0(C,L)=\chi(C,L)=\deg L+1$.
\end{proof}

Let $\mathfrak P_d$ be the Artin stack of pairs $(C,L)$ consisting of a prestable genus-zero curve and a line bundle of total degree $d$, with isomorphisms of both the curve and the line bundle. The morphism $\mathfrak P_d\to\mathfrak M_0$ forgetting $L$ is smooth: for an infinitesimal extension of the curve, the obstruction to extending the line bundle lies in $H^2(C,\OO_C)=0$. The relative Picard stack supplies algebraicity and local finite presentation. In particular, $\mathfrak P_d$ is smooth, although it has positive-dimensional stabilizers. Keeping the scalar automorphisms of $L$ is necessary for the following presentation.

\begin{Lemma}\label{lem-local-pair-deformation}
Let $x=[f:C\to\PP^r]$ be a stable map, set $L=f^*\OO(1)$, and let $z_1,\ldots,z_s$ be the nodes of $C$. There are a smooth connected scheme $S$, a point $0\in S$, and a smooth morphism $S\to\mathfrak P_d$ mapping $0$ to $(C,L)$, with pulled-back universal pair $(\nu:\mathcal C\to S,\mathcal L)$, such that $R^1\nu_*\mathcal L=0$ and $\mathcal E=\nu_*\mathcal L$ is a trivial vector bundle of rank $d+1$ whose formation commutes with arbitrary base change. After an \'{e}tale localization and shrinking, there are regular functions $q_1,\ldots,q_s$ on $S$ such that $(q_1,\ldots,q_s):S\to\mathbb A^s$ is smooth, the curve $\mathcal C$ has local equation $u_jv_j=q_j$ near $z_j$, and the locus of singular curves has equation $q_1\cdots q_s=0$.
\end{Lemma}
\begin{proof}
Choose a smooth scheme chart for $\mathfrak P_d$ through $(C,L)$. Since $\mathfrak P_d\to\mathfrak M_0$ is smooth, the independent node-smoothing parameters on a chart for $\mathfrak M_0$ remain part of a regular system of parameters after pullback. An \'{e}tale refinement separates the nodes and the boundary branches; shrinking then gives the functions $q_j$ and the asserted local equations. Their differentials are independent at $0$, so, after shrinking further, $(q_1,\ldots,q_s):S\to\mathbb A^s$ is smooth. Lemma~\ref{lem-h1}, upper semicontinuity, and cohomology and base change give, after shrinking, $R^1\nu_*\mathcal L=0$ and a locally free pushforward of rank $d+1$ compatible with base change. Shrink again to trivialize this bundle, and take a connected neighborhood of $0$.
\end{proof}

Fix such a trivialization and set $W=\kk^{d+1}$ and $\mathbb M=\Hom(V^*,W)=\Mat_{(d+1)\times(r+1)}$. On $S\times\mathbb M$ the tautological homomorphism $V^*\otimes\OO\to\mathcal E$ induces, by adjunction, a homomorphism $V^*\otimes\OO_{\mathcal C}\to\mathcal L$ on the pulled-back curve. Let $U\subset S\times\mathbb M$ be the open subset over which this homomorphism is surjective and the associated map to $\PP(V)$ is stable. Surjectivity is an open condition since the curve is proper over the base, and stability is an open condition in a family of maps. The pair $(0,A_0)$, where $A_0$ is the matrix of the coordinate sections of $f$, belongs to $U$.

\begin{Proposition}\label{prop-general-open-presentation}
The natural morphism $U\to\mathcal X_{r,d}$ is smooth and its image contains $x$.
\end{Proposition}
\begin{proof}
There is a natural identification $U=S\times_{\mathfrak P_d}\mathcal X_{r,d}$, where $\mathcal X_{r,d}\to\mathfrak P_d$ maps a stable map $g:C'\to\PP(V)$ to the pair $(C',g^*\OO(1))$. Indeed, an object of the fiber product is a stable map together with an identification of its underlying pair with the pair pulled back from $S$. Its coordinate sections give exactly a generating homomorphism $V^*\otimes\OO\twoheadrightarrow\mathcal L$ on the pulled-back curve, that is, a point of $U$. Conversely, such a quotient defines a map to $\PP(V)$, with its canonical identification of the pullback of $\OO(1)$ with $\mathcal L$. These constructions are inverse to each other, in families and on morphisms. An automorphism compatible with the specified identification of pairs is the identity, so this fiber product is the indicated open subscheme of the trivial vector bundle $S\times\mathbb M$. Therefore $U\to\mathcal X_{r,d}$ is the base change of the smooth morphism $S\to\mathfrak P_d$. The point $(0,A_0)$ maps to $x$.
\end{proof}

Multiplying a matrix by a nonzero scalar leaves the associated projective map unchanged, since this is absorbed by a scalar automorphism of $L$. The chart is therefore a smooth presentation, not an \'{e}tale identification of the stable-map stack with a product. The product description below is made on this chart.

\begin{Proposition}\label{prop-boundary-matrix-product}
On $U$, the pullback of the nodal boundary is the reduced divisor $\{q_1\cdots q_s=0\}\cap U$. The pullback of $\Delta_{i,d-i}$ is the union of the branches $q_j=0$ for which the two parts of the partial normalization at the $j$th node have degrees $i$ and $d-i$. Every rank condition on the section homomorphism $A:V^*\to H^0(\mathcal C_\sigma,\mathcal L_\sigma)$, $\sigma\in S$, is defined by minors in the matrix factor alone.
\end{Proposition}
\begin{proof}
The equation $u_jv_j=q_j$ shows that the corresponding node persists exactly along $q_j=0$, with multiplicity one. After shrinking, these are all the boundary branches on $S$. Along a persistent node, the degrees of $\mathcal L$ on the two parts of the partial normalization are locally constant, which gives the boundary label. Finally, $\nu_*\mathcal L$ has been trivialized on $S$, so $A$ is the tautological matrix in the second factor. Its minors contain none of the variables $q_j$.
\end{proof}

For $1\le k<\min\{r+1,d+1\}$, let $\mathcal R_k\subset\mathcal X_{r,d}$ be the determinantal substack where $\rk(A)\le k$. It is intrinsic: globally it is defined by the $(k+1)\times(k+1)$ minors of the section homomorphism $V^*\otimes\OO\to\rho_*F^*\OO(1)$. The kernel of $A$ consists of the linear forms vanishing on the image of the map, so $\dim\langle f(C)\rangle=\rk(A)-1$. On $U$, the locus $\mathcal R_k$ pulls back to $U\cap(S\times\Sigma_k)$, where $\Sigma_k\subset\mathbb M$ is the ordinary variety of matrices of rank at most $k$, which is reduced, irreducible, and of codimension $(d+1-k)(r+1-k)$. This codimension is preserved by restriction to $U$ whenever the intersection is nonempty. Matrices of rank zero or one do not occur on $U$: a single section can generate a line bundle everywhere only if that line bundle is trivial, contrary to the positivity of its degree.

For $d\ge r\ge2$, the locus of maps with nonspanning image is $\mathcal R_r$; it is nonempty and has codimension $d-r+1$. Nonemptiness follows, for example, by choosing a base-point-free $r$-dimensional subspace of $H^0(\PP^1,\OO(d))$. It is a divisor precisely for $r=d$. In this case it is the divisor $\mathcal D_{\mathrm{deg}}$ of Section~\ref{s01}, and its pullback to $U$ is $\{\det(A)=0\}\cap U$; since the determinant is an irreducible polynomial, $\det(A)$ vanishes to order one along $\mathcal D_{\mathrm{deg}}$. When $d<r$, a general map spans a $d$-plane, and $\mathcal R_d$ records the drop of the span. For $r=1$, every map of positive degree is surjective.

\begin{Remark}\label{rem-product-transversality}
Each smooth nodal boundary branch meets every smooth rank stratum transversely on the chart. At singular points of a determinantal locus, the corresponding assertion is the independence of the two groups of variables. Complete collineations turn this independence into a simultaneous normal crossings resolution.
\end{Remark}

\subsection*{The complete-collineation resolution}
Recall that $W=\kk^{d+1}$ and $\mathbb M=\Hom(V^*,W)$, and set $\ell=\min\{r,d\}$. The space of complete collineations is the closure of the graph of the rational map whose components are $[A]\mapsto[\bigwedge^jA]$, valued in $\PP(\Hom(\bigwedge^jV^*,\bigwedge^jW))$, for $2\le j\le\ell+1$. Write $Z_k\subset\PP(\mathbb M)$ for the locus of matrices of rank at most $k$.

\begin{Proposition}\label{prop-general-complete-collineations}
Successively blow up $Z_1$ and the strict transforms of $Z_2,\ldots,Z_\ell$. Every center is smooth at the time it is blown up, and the resulting variety $\Coll(V^*,W)$ is smooth. The inverse image of the locus $Z_\ell$ of matrices of nonmaximal rank is a simple normal crossings divisor. In the square case $r=d$, the final blowup, that of the strict transform of the determinant hypersurface, can be omitted; this strict transform is a smooth component of the normal crossings divisor.
\end{Proposition}
\begin{proof}
This is the construction of the space of complete collineations of \cite{Vai}; see also \cite{Tha}. In the square case the last center is a smooth hypersurface in a smooth variety, hence a Cartier divisor, so blowing it up is an isomorphism. The local mechanism is Gaussian elimination: write the matrix in block form with blocks $A_{11},A_{12},A_{21},A_{22}$, where $A_{11}$ has size $k\times k$. On the open set where $A_{11}$ is invertible, the matrix is equivalent under invertible row and column operations to the block diagonal matrix with blocks $A_{11}$ and the Schur complement $A_{22}-A_{21}A_{11}^{-1}A_{12}$. The residual rank conditions are therefore determinantal conditions on a smaller matrix. The successive blowups separate these residual rank conditions, yielding the stated smooth centers and normal crossings boundary.
\end{proof}

Let $\mathbb M^\times=\mathbb M\setminus\{0\}$ and let $\widetilde{\mathbb M}^{\times}$ be the pullback of $\Coll(V^*,W)$ along the principal $\mathbb G_m$-bundle $\mathbb M^\times\to\PP(\mathbb M)$. Since blowing up commutes with flat base change, $\widetilde{\mathbb M}^{\times}\to\mathbb M^\times$ is the composition of the blowups of the strict transforms of the punctured rank loci $\Sigma_k\setminus\{0\}$, and the assertions of Proposition~\ref{prop-general-complete-collineations} hold for it. All matrices occurring on $U$ are nonzero.

\begin{Proposition}\label{prop-relative-complete-collineations}
On a chart $U\subset S\times\mathbb M^\times$, perform the same successive blowups along the strict transforms of the restricted rank loci, omitting empty centers and, in the square case, the final Cartier center. The resulting morphism $\mu_U:\widetilde U\to U$ is proper and birational, and $\widetilde U$ is an open subset of $S\times\widetilde{\mathbb M}^{\times}$; in particular, it is smooth. The inverse image of the locus of nonmaximal rank and the pullbacks of the nodal boundary branches together form a simple normal crossings divisor on $\widetilde U$.
\end{Proposition}
\begin{proof}
Every center on the chart is the restriction to an open subset of a product $S\times\Sigma_k$ or of its strict transform. Blowing up commutes with flat base change, in particular with restriction to an open set and with the product with $S$. The entire sequence on $U$ is thus the restriction of the product sequence, proving the description of $\widetilde U$ and its smoothness. The morphism $\mu_U$ is a composition of blowups, hence proper, and it is an isomorphism over the dense locus of maximal rank, hence birational. On the resolved matrix factor choose local equations $y_1,\ldots,y_a$ of the components of the normal crossings divisor of Proposition~\ref{prop-general-complete-collineations}; they are part of a regular system of parameters. Together with the independent parameters $q_1,\ldots,q_s$ vanishing at the point under consideration on $S$, they are part of a regular system of parameters on the product, and the total divisor has local equation $q_1\cdots q_s\,y_1\cdots y_a=0$, after omitting factors that are units. Moreover, the inverse image of each lower rank locus is supported on the exceptional divisors introduced up to its blowup. Thus the same model resolves every rank locus simultaneously with the nodal boundary.
\end{proof}

\begin{Proposition}\label{prop-determinantal-log-pair}
Let $S$ be a smooth variety and let $B_S=\sum_j b_jB_j$ be a rational divisor with simple normal crossings support and $0\le b_j<1$. Let $N\ge2$, set $\mathbb M_N^\times=\Mat_{N\times N}\setminus\{0\}$, and let $D_N^\times=\{\det A=0\}\cap\mathbb M_N^\times$. Then the pair
$
(S\times\mathbb M_N^\times,\,S\times D_N^\times+\pr_S^*B_S)
$
is plt. 

For every rational number $0\le c<1$, the pair
$
(S\times\mathbb M_N^\times,\,c(S\times D_N^\times)+\pr_S^*B_S)
$
is klt. The product of $S$ with the complete-collineation blowup sequence is a log resolution of both pairs. For $1\le k\le N-2$, let $E_k$ be the exceptional divisor over the locus of matrices of rank at most $k$ and set $h=N-k$. Then, for every rational number $0\le c\le1$,
$
a_{S\times\mathbb M_N^\times,\,c(S\times D_N^\times)+\pr_S^*B_S}(S\times E_k)=h^2-ch.
$
\end{Proposition}
\begin{proof}
By Proposition~\ref{prop-general-complete-collineations}, the complete-collineation sequence $\mu:\widetilde{\mathbb M}_N^\times\to\mathbb M_N^\times$ has smooth centers, and the strict transform $\widetilde D$ of $D_N^\times$ together with the exceptional divisors $E_1,\ldots,E_{N-2}$ forms a simple normal crossings divisor. Taking the product with $S$ and adding the pullback of $B_S$, whose local equations involve only the parameters of $S$, we obtain a simple normal crossings divisor. Hence $\mathrm{id}_S\times\mu$ is a log resolution of both pairs.

The coefficient of $S\times E_k$ in the crepant pullback of the boundary can be computed at the generic point of $E_k$, which lies over a matrix of rank exactly $k$. Near such a matrix all earlier centers are absent, and the rank-$k$ locus is smooth of codimension $h^2$. In the notation of the proof of Proposition~\ref{prop-general-complete-collineations}, its ideal is generated by the entries of the $h\times h$ Schur complement. The exceptional fiber of its blowup is the projective space of these residual matrices. A general point of this fiber represents a matrix of full rank $h$, so it lies outside the later strict transforms of the rank loci. Thus the discrepancy at the generic point of $E_k$ is computed by this single blowup. The determinant has multiplicity $h$ along the center, since it is the product of the unit $\det A_{11}$ and the determinant of the Schur complement. Consequently, $\ord_{E_k}(K_{\widetilde{\mathbb M}_N^\times}-\mu^*K_{\mathbb M_N^\times})=h^2-1$ and $\ord_{E_k}(\mu^*D_N^\times)=h$. Since the centers are products with $S$, every local equation of $B_S$ has order zero along $S\times E_k$. Therefore the coefficient of $S\times E_k$ in the crepant pullback is $1-h^2+ch$, that is, the log discrepancy is $h^2-ch$.

For $c=1$, the crepant pullback is a log smooth subpair in which $S\times\widetilde D$ has coefficient one, the divisors $S\times E_k$ have coefficients $1-h(h-1)<0$, and the components of the pullback of $B_S$ have coefficients $b_j<1$. Since $\widetilde D$ is smooth, no two components of coefficient one meet, and the pair is plt by the criteria recalled in Section~\ref{s01}. For $c<1$, all coefficients are less than one, since $h^2-ch>0$, and the pair is klt.
\end{proof}

\begin{Corollary}\label{cor-general-determinant-boundary}
Assume $d\ge2$. Let $\mathcal D_{\mathrm{deg}}\subset\mathcal X_{d,d}$ be the reduced divisor of maps with nonspanning image and set $B_\Delta=\sum_{i=1}^{\lfloor d/2\rfloor}b_i\Delta_{i,d-i}$ with rational numbers $0\le b_i<1$. Then $(\mathcal X_{d,d},\mathcal D_{\mathrm{deg}}+B_\Delta)$ is plt, and $(\mathcal X_{d,d},c\mathcal D_{\mathrm{deg}}+B_\Delta)$ is klt for every rational number $0\le c<1$.
\end{Corollary}
\begin{proof}
Use the smooth presentations $U\to\mathcal X_{d,d}$ of Proposition~\ref{prop-general-open-presentation}, which cover $\mathcal X_{d,d}$. By Proposition~\ref{prop-boundary-matrix-product} and the discussion following it, the pullback of $\mathcal D_{\mathrm{deg}}$ is the determinant divisor in the square matrix factor, of size $N=d+1\ge3$, and the pullback of $B_\Delta$ is the restriction of $\pr_S^*B_S$, where $B_S$ is a combination with coefficients $b_i<1$ of the coordinate divisors $\{q_j=0\}$ of the source-deformation factor. Since $U$ is open in $S\times\mathbb M_N^\times$, Proposition~\ref{prop-determinantal-log-pair} applies on every chart, and the plt and klt properties descend along smooth surjective morphisms.
\end{proof}

For $d=4$, the locus of matrices of rank at most one is empty on the charts $U$. The only nonempty blowup centers are the locus of rank at most two and then the strict transform of the locus of rank at most three. Their codimensions at the respective generic points are $9$ and $4$, and the determinant has orders $3$ and $2$ along them. Thus the corresponding exceptional log discrepancies are $9-3c$ and $4-2c$; for $c=1$ they are $6$ and $2$. The strict transform of the determinant divisor has log discrepancy $1-c$, and every nodal branch has order zero along these exceptional divisors. The simultaneous normal crossings model also controls all divisorial valuations centered on intersections of these strata.

Theorem~\ref{thm-introduction-determinantal} of the Introduction is the combination of Propositions~\ref{prop-general-open-presentation}, \ref{prop-boundary-matrix-product}, and~\ref{prop-relative-complete-collineations} with Corollary~\ref{cor-general-determinant-boundary}.

\section{Log Fano structures for target dimensions at most four}\label{sec-p1}
Set $\mathcal X_r=\overline{\mathcal M}_{0,0}(\PP^r,4)$ and $X_r=\overline M_{0,0}(\PP^r,4)$, and write $\pi_r:\mathcal X_r\to X_r$. Set $\Delta_1=\Delta_{1,3}$ and $\Delta_2=\Delta_{2,2}$. We first verify that the stack and coarse normalizations of divisors agree in degree four.

\begin{Lemma}\label{lem-quartic-no-div-stab}
For every $r\ge1$, the locus of points of $\mathcal X_r$ with nontrivial stabilizer has codimension at least two. In particular, $K_{\mathcal X_r}=\pi_r^*K_{X_r}$ and the pullback of each reduced prime divisor of $X_r$ is reduced.
\end{Lemma}
\begin{proof}
The inertia stack of $\mathcal X_r$ is finite and unramified over $\mathcal X_r$. Its identity section is open and closed, so the image of its complement is closed. This image is the locus of points with nontrivial stabilizer. Consider first a map $f:\PP^1\to\PP^r$ with smooth source and nontrivial automorphism group $G=\Aut(\PP^1,f)$. The map $f$ factors through the quotient $\PP^1\to\PP^1/G\simeq\PP^1$, so its degree is divisible by $|G|$. Hence $|G|$ divides four, and $G$ contains an involution. After a change of coordinate on the source, this involution is $z\mapsto-z$, so $f(z)=g(z^2)$ for a map $g:\PP^1\to\PP^r$ of degree two. Such maps $g$ form an open subset of a projective space of dimension $3(r+1)-1$. The centralizer of the involution in $\PGL_2$ contains the one-dimensional torus $z\mapsto\lambda z$, which acts on the set of such maps $g$ by $g(w)\mapsto g(\lambda^2w)$; the stabilizers are finite, since a nonconstant map has finitely many automorphisms, and maps $g$ in the same orbit give isomorphic maps of degree four. Hence the locus of such maps in $\mathcal X_r$ has dimension at most $3(r+1)-2$, whereas $\dim\mathcal X_r=5(r+1)-4$. Its codimension is at least $2r\ge2$.

The boundary divisors are $\Delta_1$ and $\Delta_2$, and they are irreducible; see Section~\ref{s01}. It therefore suffices to exhibit in each of them a point with trivial stabilizer. Take a point of $\Delta_1$ whose source has two components, of degrees $1$ and $3$. The unequal degrees prevent the interchange of the components. The component of degree one has no nontrivial automorphism commuting with the map. For $r\ge2$ the component of degree three can be chosen to map birationally onto its image; for $r=1$ it can be chosen to be a triple cover of $\PP^1$ with trivial automorphism group, for instance one with four simple branch points. Take next a point of $\Delta_2$ whose source has two components of degree two. For $r\ge2$, choose the two maps to be embeddings with distinct conics as images, so that each component has trivial automorphism group and the components cannot be interchanged. For $r=1$, choose double covers with distinct branch divisors, attached at points that are not ramification points; the deck involutions do not fix the node and the components cannot be interchanged. Thus the generic stabilizer of either boundary divisor is trivial. The remaining boundary strata have codimension at least two. The final assertions follow from the ramification formula of Section~\ref{s01}, since $\pi_r$ is \'{e}tale in codimension one.
\end{proof}

\subsection*{Quartic divisor classes}
Let $H$ be the incidence divisor, with $H=0$ for $r=1$. Formula~\eqref{eq-general-tangency} gives $T=\frac34H+\frac34\Delta_1+\Delta_2$; set $P=H+\Delta_1+4\Delta_2$.

\begin{Proposition}\label{prop-quartic-numerics}
For every $r\ge1$, the anticanonical class of $X_r$ is
$$
-K_{X_r}=(r-1)H+\frac{5-r}{2}T-\frac14P.
\eqnumber{eq-quartic-numerics}
$$
Moreover, $\Nef(X_1)=\langle T,P\rangle$ and $\Nef(X_r)=\langle H,T,P\rangle$ for $r\ge2$. Each displayed generator is semiample, and these are simplicial cones of full dimension. In particular, $-K_{X_r}$ is not nef.
\end{Proposition}
\begin{proof}
Lemma~\ref{lem-quartic-no-div-stab} permits the use of the stack formula \eqref{eq-general-canonical} on the coarse space. For $d=4$, it gives $K_{X_r}=-\frac58(r+1)H+\frac38(r+1)\Delta_1+\frac12(r+1)\Delta_2-2(\Delta_1+\Delta_2)$. Substituting the definitions of $T$ and $P$ proves \eqref{eq-quartic-numerics}, also for $r=1$, where $K_{X_1}=-\frac54\Delta_1-\Delta_2$.

The quotient $Y_4$ is isomorphic to $\PP^1$, being a normal projective curve dominated by $\overline M_{0,4}\simeq\PP^1$. The normalized class $\widetilde\Delta_2$ has positive degree, since its pullback is the sum of the three boundary points of $\overline M_{0,4}$. Hence $\Nef(Y_4)=\RR_{\ge0}\widetilde\Delta_2$, and every rational nef class on $Y_4$ is semiample. Formula~\eqref{eq-general-v} gives $v(\widetilde\Delta_2)=\frac12T+\Delta_2=\frac38P$. Proposition~\ref{prop-general-nef-ample} therefore gives the stated cones and the semiampleness of their generators; for $r\ge2$ see also \cite[Remark~5.1]{CHSample} and \cite[Section~2]{CCC}. The generators are linearly independent by Proposition~\ref{prop-general-nef-ample}(i), and their number is the Picard number by \eqref{eq-general-picard}. Since the coefficient of $P$ in \eqref{eq-quartic-numerics} is negative, $-K_{X_r}$ is not nef. In degree four the independence of $H,\Delta_1,\Delta_2$ can also be checked directly on the test families in the proof of Proposition~\ref{prop-general-nef-ample}: a line in the factor $\PP^{r-1}$ of the source of $\alpha$, the curve $\gamma$, and the factor $\overline M_{0,4}\simeq\PP^1$ of the source of $\alpha$ have intersection numbers $(4,-4,0)$, $(0,4,-1)$, and $(0,-4,3)$ with $(H,\Delta_1,\Delta_2)$, and the last two vectors remain independent after deleting the first entry, which is the case $r=1$.
\end{proof}

The inverse change of basis, used below, is
$$
\Delta_1=-H+2T-\frac12P,\qquad \Delta_2=-\frac12T+\frac38P.
\eqnumber{eq-quartic-inverse}
$$
The first formula omits $H$ for $r=1$. The second has no $H$-term: directly, $P-\frac43T=\frac83\Delta_2$.

\begin{thm}\label{thm-p1-fano-type}
The pair $(X_1,\frac23\Delta_1)$ is log Fano.
\end{thm}
\begin{proof}
By Lemma~\ref{lem-boundary-snc}, on a suitable \'{e}tale chart of $\mathcal X_1$ the pullback of $\Delta_1$ is a reduced divisor with simple normal crossings. Its coefficient $\frac23$ is less than one, so the pair $(\mathcal X_1,\frac23\Delta_1)$ is klt. Lemmas~\ref{lem-quartic-no-div-stab} and~\ref{lem-coarse-klt-descent} show that $(X_1,\frac23\Delta_1)$ is klt. Formulas~\eqref{eq-quartic-numerics} and~\eqref{eq-quartic-inverse} give $-(K_{X_1}+\frac23\Delta_1)=\frac23T+\frac1{12}P$. Both coefficients are positive, so this class lies in the interior of the full-dimensional nef cone of Proposition~\ref{prop-quartic-numerics}, hence it is ample.
\end{proof}

\begin{thm}\label{thm-p2-fano-type}
The pair $(X_2,\frac23\Delta_1)$ is log Fano.
\end{thm}
\begin{proof}
The same normal crossings and coarse-descent argument shows that the pair is klt. By \eqref{eq-quartic-numerics} and \eqref{eq-quartic-inverse}, its log anticanonical class is $\frac53H+\frac16T+\frac1{12}P$. All coefficients are positive, so it is ample by Proposition~\ref{prop-quartic-numerics}.
\end{proof}

Let $\NI_3\subset X_3$ denote the reduced divisor obtained by taking the closure of the divisorial part of the locus of maps with smooth source that are not embeddings. Its general point is the normalization map of an irreducible rational quartic with one node. Its class is computed in \cite[proof of Theorem~1.1]{CCC}; for $d=4$ it is \cite[Section~2]{CCC}
$$
\NI_3=\frac32H-\frac12\Delta_1-\Delta_2=2H-\frac12T-\frac18P.
\eqnumber{eq-NI-class}
$$
We recall the computation of the first expression. Write $\NI_3=aH+b_1\Delta_1+b_2\Delta_2$. The three test pencils of \cite[proof of Theorem~1.1]{CCC}, namely a pencil of lines attached at its base point to a fixed twisted cubic, a pencil of conics attached at one of its base points to a fixed conic, and a pencil of curves of type $(1,3)$ on a smooth quadric surface, have intersection numbers $(1,-1,0)$, $(1,3,-1)$, and $(2,6,0)$ with $(H,\Delta_1,\Delta_2)$, and $2$, $1$, and $0$ with $\NI_3$. This gives $a-b_1=2$, $a+3b_1-b_2=1$, and $2a+6b_1=0$, whence $a=\frac32$, $b_1=-\frac12$, and $b_2=-1$. The second expression follows from \eqref{eq-quartic-inverse}.

\begin{thm}\label{thm-p3-fano-type}
There is a rational number $\varepsilon_0>0$ such that $B_3=\frac12\Delta_1+\varepsilon \NI_3$ defines a log Fano pair $(X_3,B_3)$ for every rational number $0<\varepsilon<\varepsilon_0$.
\end{thm}
\begin{proof}
The pair $(X_3,\frac12\Delta_1)$ is klt by Lemmas~\ref{lem-boundary-snc}, \ref{lem-quartic-no-div-stab}, and~\ref{lem-coarse-klt-descent}. Since $\NI_3$ is effective and $X_3$ is $\QQ$-factorial, its log canonical threshold with respect to this pair is positive. Choose a rational number $\varepsilon_0>0$ not larger than that threshold and not larger than $\frac54$. Formulas~\eqref{eq-quartic-numerics}, \eqref{eq-quartic-inverse}, and \eqref{eq-NI-class} give $-(K_{X_3}+B_3)=(\frac52-2\varepsilon)H+\frac{\varepsilon}{2}T+\frac{\varepsilon}{8}P$. For $0<\varepsilon<\varepsilon_0$, the pair is klt and all three coefficients are positive. Proposition~\ref{prop-quartic-numerics} then gives ampleness.
\end{proof}

Let $D=D_{\mathrm{deg}}\subset X_4$ be the reduced divisor of maps whose images lie in a hyperplane. By \eqref{eq-general-Ddeg} and \eqref{eq-quartic-inverse}, $D=\frac58H-\frac38\Delta_1-\frac12\Delta_2=H-\frac12T$. By Lemma~\ref{lem-quartic-no-div-stab}, its pullback to $\mathcal X_4$ is the reduced determinantal divisor $\mathcal D_{\mathrm{deg}}$. In what follows we use the same symbol for a divisor on $X_4$ and for its pullback to $\mathcal X_4$. Corollary~\ref{cor-general-determinant-boundary} shows that $(\mathcal X_4,D+\frac12\Delta_1)$ is plt.

\begin{Lemma}\label{lem-Ddeg-prime}
The divisor $D$ is prime, both on the stack and on the coarse space.
\end{Lemma}
\begin{proof}
Let $\mathscr H\to(\PP^4)^*$ be the universal hyperplane. The relative stable-map stack $\mathcal I=\overline{\mathcal M}_{0,0}(\mathscr H/(\PP^4)^*,4)$ is Zariski-locally trivial over $(\PP^4)^*$ with irreducible fiber $\overline{\mathcal M}_{0,0}(\PP^3,4)$. Thus $\mathcal I$ is irreducible. The image of its proper morphism to $\mathcal X_4$ is exactly the locus of maps with nonspanning image. This locus is a divisor by the matrix presentation of Section~\ref{sec-smooth-presentation}, and it is reduced by its determinantal equation. Its image in the coarse space is irreducible and reduced as well, proving the claim.
\end{proof}

Fix $p\in\PP^4$ and a hyperplane $\Pi\simeq\PP^3$ not containing $p$. Let $X_4^\circ\subset X_4$ be the open subset of maps whose images avoid $p$. By Lemma~\ref{lem-projection-bundle}, projection from $p$ gives a morphism $\varphi_p:X_4^\circ\to X_3$, and the complement of $X_4^\circ$ has codimension at least three. Define $N_p$ as the closure of the pullback divisor $\varphi_p^*\NI_3$. It is effective, and it is $\QQ$-Cartier since $X_4$ is $\QQ$-factorial. On stacks the projection is a vector bundle of rank five, parametrizing the choices of a fifth section of $f^*\OO_{\PP^3}(1)$; hence the pullback of the reduced divisor $\pi_3^*\NI_3$ is reduced, and by Lemma~\ref{lem-quartic-no-div-stab} the divisor $N_p$ is reduced as well. By Lemma~\ref{lem-projection-bundle} and \eqref{eq-NI-class}, $[N_p]=\frac32H-\frac12\Delta_1-\Delta_2=2H-\frac12T-\frac18P$.

\begin{Lemma}\label{lem-N-not-D}
The divisor $N_p$ does not contain $D$.
\end{Lemma}
\begin{proof}
Choose a hyperplane $\Pi'\simeq\PP^3$ not containing $p$, and a smooth rational quartic curve $C\subset\Pi'$. Such a quartic exists as a smooth curve of type $(1,3)$ on a smooth quadric surface. The projection from $p$ restricts to a linear isomorphism $\Pi'\to\Pi$, so the projected map is an embedding. Since being a closed embedding is an open condition in a family of maps from proper curves, the embeddings form an open subset of $X_3$, which is disjoint from $\NI_3$. Hence the point of $X_3$ corresponding to the projected map is outside $\NI_3$. The corresponding point of $X_4$ lies in $D\cap X_4^\circ$ but not in $N_p$, since $N_p\cap X_4^\circ$ is exactly the pullback of $\NI_3$. Since $D$ is prime by Lemma~\ref{lem-Ddeg-prime}, it is not a component of $N_p$.
\end{proof}

\begin{Lemma}\label{lem-plt-perturbation}
Let $(Y,D_0+\Gamma)$ be a plt pair, where $D_0$ is a prime divisor and $\lfloor D_0+\Gamma\rfloor=D_0$. Let $M\ge0$ be a $\QQ$-Cartier divisor such that $D_0\not\subset\Supp(M)$. Then there is a rational number $t_0>0$ such that $(Y,D_0+\Gamma+tM)$ is plt for every rational number $0<t<t_0$. The same statement holds for a smooth Deligne--Mumford stack of finite type, with singularities tested on smooth charts.
\end{Lemma}
\begin{proof}
Choose a log resolution $\mu:\widetilde Y\to Y$ of $(Y,D_0+\Gamma+M)$, let $\widetilde D_0$ be the strict transform of $D_0$, and write $K_{\widetilde Y}+\widetilde D_0+\Gamma_{\widetilde Y}=\mu^*(K_Y+D_0+\Gamma)$. Every coefficient of $\Gamma_{\widetilde Y}$ is less than one: for the strict transforms of the components of $\Gamma$ this is the assumption $\lfloor D_0+\Gamma\rfloor=D_0$, and for the exceptional divisors it is the plt condition. Moreover, $\coeff_{\widetilde D_0}(\mu^*M)=0$ since $D_0\not\subset\Supp(M)$. The divisor $\mu^*M$ has finitely many components. For each component $E$ of $\mu^*M$, including the strict transforms of the components of $M$, the coefficient of $E$ in the crepant pullback of $D_0+\Gamma+tM$ is $\coeff_E\Gamma_{\widetilde Y}+t\ord_E(M)$, and it is less than one precisely when $t<(1-\coeff_E\Gamma_{\widetilde Y})/\ord_E(M)$. Choose a positive rational number $t_0$ not exceeding any of these finitely many positive numbers, or any positive rational number if $M=0$. For $0<t<t_0$ the resulting crepant subpair is log smooth, all its coefficients are at most one, and $\widetilde D_0$, which is smooth and irreducible, is its only component of coefficient one. Hence this subpair is plt with all $\mu$-exceptional coefficients less than one, and so $(Y,D_0+\Gamma+tM)$ is plt.

For a stack, cover it by finitely many smooth charts that are quasi-compact schemes. On a chart the pullback of $D_0$ may be reducible, but its components are pairwise disjoint since the pair is plt \cite[Proposition~5.51]{KM}. None of these components is contained in the pullback of $\Supp(M)$: the restriction of a smooth chart to the preimage of $D_0$ is an open morphism to the irreducible stack $D_0$, so each component dominates $D_0$. The argument above therefore applies verbatim, with $\widetilde D_0$ a disjoint union of smooth divisors, and one takes the minimum of the finitely many resulting thresholds.
\end{proof}

Apply Lemma~\ref{lem-plt-perturbation} on the stack $\mathcal X_4$ to $D_0=D$, $\Gamma=\frac12\Delta_1$, and $M=N_p$, using Lemmas~\ref{lem-Ddeg-prime} and~\ref{lem-N-not-D}. There is a rational number $t_0>0$ such that $(\mathcal X_4,D+\frac12\Delta_1+tN_p)$ is plt for every rational number $0<t<t_0$. Choose rational numbers $0<t<\min\{t_0,1\}$ and $0<\varepsilon<t/4$, and set
$$
B_4=(1-t+\varepsilon)D+tN_p+\left(\frac12-\varepsilon\right)\Delta_1.
\eqnumber{eq-explicit-B4}
$$
All coefficients in this expression are positive; indeed, $1-t+\varepsilon>0$ and $\frac12-\varepsilon>\frac14$.

\begin{Proposition}\label{prop-B4-klt}
The pair $(\mathcal X_4,B_4)$ is klt.
\end{Proposition}
\begin{proof}
Set $B_{\mathrm{plt}}=D+\frac12\Delta_1+tN_p$. The pair $(\mathcal X_4,B_{\mathrm{plt}})$ is plt, and the components of the pullback of $D$ to a chart are its only components of coefficient one. Moreover, $B_{\mathrm{plt}}-B_4=(t-\varepsilon)D+\varepsilon\Delta_1$ is effective. Subtracting it can only increase log discrepancies, since its pullback to any birational model of a chart is effective. Every divisorial valuation other than those of the components of $D$ already has positive log discrepancy for the plt pair. Along $D$, the new log discrepancy is $t-\varepsilon>0$. Thus all log discrepancies are positive.
\end{proof}

\begin{Proposition}\label{prop-B4-ample}
For the boundary in \eqref{eq-explicit-B4}, the log anticanonical class is
$$
-(K_{X_4}+B_4)=\left(\frac52-t-2\varepsilon\right)H+\frac{5\varepsilon}{2}T+\left(\frac t8-\frac\varepsilon2\right)P,
\eqnumber{eq-explicit-B4-anticanonical}
$$
and it is ample.
\end{Proposition}
\begin{proof}
Substitute $D=H-\frac12T$, $N_p=2H-\frac12T-\frac18P$, and \eqref{eq-quartic-inverse} into \eqref{eq-explicit-B4}. The coefficients of $B_4$ in the basis $H,T,P$ are $\frac12+t+2\varepsilon$, $\frac12-\frac52\varepsilon$, and $-\frac14-\frac t8+\frac\varepsilon2$, respectively. Subtracting them from those of $-K_{X_4}=3H+\frac12T-\frac14P$, given by \eqref{eq-quartic-numerics}, yields \eqref{eq-explicit-B4-anticanonical}. The coefficient of $T$ is positive since $\varepsilon>0$, and the coefficient of $P$ is positive since $\varepsilon<t/4$. The coefficient of $H$ satisfies $\frac52-t-2\varepsilon>\frac52-\frac32t>1$. Therefore the class lies in the interior of $\Nef(X_4)$ and is ample by Proposition~\ref{prop-quartic-numerics}.
\end{proof}

\begin{thm}\label{thm-p4-fano-type}
The boundary $B_4$ in \eqref{eq-explicit-B4} defines a log Fano pair $(X_4,B_4)$.
\end{thm}
\begin{proof}
The pair $(\mathcal X_4,B_4)$ is klt by Proposition~\ref{prop-B4-klt}. Lemmas~\ref{lem-quartic-no-div-stab} and~\ref{lem-coarse-klt-descent} imply that the coarse pair $(X_4,B_4)$ is klt, and Proposition~\ref{prop-B4-ample} proves the ampleness of its log anticanonical class.
\end{proof}

\begin{Corollary}\label{cor-quartic-fano-type}
The variety $\overline M_{0,0}(\PP^r,4)$ is of Fano type for $1\le r\le4$.
\end{Corollary}
\begin{proof}
Use Theorems~\ref{thm-p1-fano-type}, \ref{thm-p2-fano-type}, \ref{thm-p3-fano-type}, and~\ref{thm-p4-fano-type}, with boundaries $B_1=B_2=\frac23\Delta_1$, $B_3=\frac12\Delta_1+\varepsilon \NI_3$, and $B_4$ as in \eqref{eq-explicit-B4}, respectively.
\end{proof}

This proves Theorem~\ref{thm-introduction-base} of the Introduction.

\section{Cox rings and reductive quotients}\label{sec-target-reduction}
The purpose of this section is to transfer finite generation of Cox rings from the target $\PP^d$ to every larger projective space. The algebraic input is the behavior of Mori dream spaces and of the singularities of Cox rings under reductive good quotients \cite[Theorem~6]{BGLM}.

Throughout this section, let $r\ge d\ge1$, let $V$ and $W$ be vector spaces with $\dim V=r+1$ and $\dim W=d+1$, and set $G_{r,d}=\Gr(d+1,V)$. Write $\mathcal S\subset V\otimes\OO_{G_{r,d}}$ for the tautological subbundle. The projective bundle $\PP_{G_{r,d}}(\mathcal S)\subset G_{r,d}\times\PP(V)$ is the universal $d$-plane in $\PP(V)$. Let $\mathcal Z_{r,d}=\overline{\mathcal M}_{0,0}\bigl(\PP_{G_{r,d}}(\mathcal S)/G_{r,d},d\bigr)$ be the stack of relative stable maps of degree $d$, and let $Z_{r,d}$ be its coarse space. A point is represented by a pair $(\Lambda,[f:C\to\PP(\Lambda)])$, where $\Lambda\subset V$ is a subspace of dimension $d+1$. Forgetting $\Lambda$ defines a morphism $\mathcal Z_{r,d}\to\mathcal X_{r,d}$, which induces $q_{r,d}:Z_{r,d}\to X_{r,d}$. Here $\mathcal X_{d,d}$ and $X_{d,d}$ denote the spaces of stable maps of degree $d$ to $\PP(W)$.

\begin{Lemma}\label{lem-relative-space-properties}
The variety $Z_{r,d}$ is normal, irreducible, projective, and $\QQ$-factorial. The morphism $q_{r,d}$ is surjective and birational.
\end{Lemma}
\begin{proof}
On an open set $\Omega\subset G_{r,d}$ over which $\mathcal S$ is trivial, the relative stack is $\Omega\times\mathcal X_{d,d}$ and its coarse space is $\Omega\times X_{d,d}$, since the formation of coarse spaces commutes with flat base change. Since $\Omega$ is smooth and $X_{d,d}$ has finite quotient singularities, so does this product. Thus $Z_{r,d}$ is normal and $\QQ$-factorial. It is irreducible since it is a Zariski-locally trivial bundle over the irreducible Grassmannian with irreducible fiber $X_{d,d}$. The morphism $\mathcal Z_{r,d}\to G_{r,d}\times\mathcal X_{r,d}$ is a closed immersion: a stable map to $\PP(V)$ factors through $\PP(\Lambda)$ precisely when the linear forms vanishing on $\Lambda$ are mapped to zero by the section homomorphism, which is a closed condition, and stability does not depend on whether the target is $\PP(\Lambda)$ or $\PP(V)$. Hence the induced morphism $Z_{r,d}\to G_{r,d}\times X_{r,d}$ of coarse spaces is proper and quasi-finite, therefore finite. Since $G_{r,d}\times X_{r,d}$ is projective, so is $Z_{r,d}$.

By Lemma~\ref{lem-h1}, the section homomorphism of a stable map of degree $d$ has rank at most $d+1$, so the image of the map spans a projective subspace of dimension at most $d$. It is therefore contained in a $d$-plane, proving surjectivity. More explicitly, if its span is $\PP(\Lambda_0)$ with $\dim\Lambda_0=j+1$, the choices of $\Lambda$ are parametrized by $\Gr(d-j,V/\Lambda_0)$. On the open locus of maps whose image spans a $d$-plane, the only choice is the span itself. The span varies algebraically there: it is the image of the dual of the section homomorphism, which has constant rank $d+1$ on this locus. This construction gives an inverse of $q_{r,d}$ over that open locus, which is nonempty, since a rational normal curve of degree $d$ spans a $d$-plane, and therefore dense in the irreducible variety $X_{r,d}$; its inverse image is dense in the irreducible variety $Z_{r,d}$. Hence $q_{r,d}$ is birational.
\end{proof}

Set $\LL_{r,d}=\Hom(W,V)$ and let $\LL_{r,d}^{\circ}\subset \LL_{r,d}$ be the open subset of injective maps. Let $F_{r,d}$ be the image of $\LL_{r,d}^{\circ}$ in $\PP(\LL_{r,d})$, that is, the open locus of classes of injective linear maps. The projective frame bundle $F_{r,d}\to G_{r,d}$, sending $[a]$ to $\im(a)$, is a Zariski-locally trivial principal $\PGL(W)$-bundle. Set $\widehat Z_{r,d}=\PP(\LL_{r,d})\times X_{d,d}$. The group $\PGL(W)$ acts on $\widehat Z_{r,d}$ by $g\cdot([a],[f])=([a\circ g^{-1}],[g\circ f])$; the action is independent of the choice of a linear representative of $g$. The open subset $F_{r,d}\times X_{d,d}$ is invariant.

\begin{Lemma}\label{lem-associated-good-quotient}
There is a $\PGL(W)$-equivariant isomorphism $F_{r,d}\times X_{d,d}\simeq Z_{r,d}\times_{G_{r,d}}F_{r,d}$, where $\PGL(W)$ acts on the right-hand side through the second factor. Consequently, $Z_{r,d}$ is the associated bundle $F_{r,d}\times^{\PGL(W)}X_{d,d}$, and the induced morphism $F_{r,d}\times X_{d,d}\to Z_{r,d}$ is a good quotient by $\PGL(W)$.
\end{Lemma}
\begin{proof}
The pullback of the universal $d$-plane to $F_{r,d}$ is canonically trivial: the morphism $F_{r,d}\times\PP(W)\to\PP_{G_{r,d}}(\mathcal S)\times_{G_{r,d}}F_{r,d}$, $([a],[w])\mapsto([a(w)],[a])$, is an isomorphism. Hence composition with frames defines an isomorphism of stacks $F_{r,d}\times\mathcal X_{d,d}\to\mathcal Z_{r,d}\times_{G_{r,d}}F_{r,d}$, $([a],[f])\mapsto\bigl((\im(a),[a\circ f]),[a]\bigr)$. Since $(a\circ g^{-1})\circ(g\circ f)=a\circ f$, it is equivariant for the displayed action on the source and for the action on the second factor of the target. The formation of coarse spaces commutes with the flat base change $F_{r,d}\to G_{r,d}$, so passing to coarse spaces gives the asserted equivariant isomorphism. The projection $Z_{r,d}\times_{G_{r,d}}F_{r,d}\to Z_{r,d}$ is the base change of the Zariski-locally trivial principal bundle $F_{r,d}\to G_{r,d}$, hence it is itself a Zariski-locally trivial principal $\PGL(W)$-bundle. In particular it is an affine morphism, since $\PGL(W)$ is affine, and its invariant functions are precisely the functions pulled back from $Z_{r,d}$. Therefore it is a good quotient, and $Z_{r,d}\simeq F_{r,d}\times^{\PGL(W)}X_{d,d}$.
\end{proof}

\begin{Remark}\label{rem-invariant-cox-description}
The quotient description makes the invariant-theoretic content of the construction explicit. Let $\Xi\subset\WDiv(Z_{r,d})$ be a subgroup mapping isomorphically onto $\Cl(Z_{r,d})$ modulo torsion, and let $\Xi'$ be its pullback to $F_{r,d}\times X_{d,d}$. The quotient morphism is a principal bundle, so these pullbacks are defined and carry canonical $\PGL(W)$-linearizations. Descent identifies the corresponding divisorial algebra on the quotient with the invariant algebra
$$
\Gamma\!\left(Z_{r,d},\bigoplus_{D\in\Xi}\OO_{Z_{r,d}}(D)\right)
\cong
\Gamma\!\left(F_{r,d}\times X_{d,d},\bigoplus_{D'\in\Xi'}\OO(D')\right)^{\PGL(W)}.
$$
The displayed identity concerns the divisorial algebras of $\Xi$ and $\Xi'$; torsion is handled by the usual character construction. Thus the target-reduction step is, at the level of total coordinate algebras, a reductive invariant-ring construction; see the proof of \cite[Theorem~6]{BGLM}.
\end{Remark}

We recall the precise quotient result needed below. In \cite{BGLM}, a Mori dream space means a normal variety with finitely generated class group and finitely generated Cox ring, without requiring projectivity or $\QQ$-factoriality. By \cite[Theorem~6]{BGLM}, if a reductive group acts on a Mori dream space in this sense, then a good quotient of an invariant open subset is again a Mori dream space in this sense. Moreover, if the spectrum of the Cox ring of the original variety is of klt type, then the spectrum of the Cox ring of the quotient is of klt type. For a projective Mori dream space, having a Cox ring whose spectrum is of klt type is equivalent to being of Fano type; see Proposition~\ref{prop-fano-type-mds}.

\begin{Lemma}\label{lem-birational-fano-type}
Let $q:Z\to X$ be a birational morphism of normal projective varieties, with $X$ $\QQ$-factorial. If $Z$ is of Fano type, then $X$ is of Fano type.
\end{Lemma}
\begin{proof}
This is a special case of \cite[Corollary~1.3]{GOST}; we include the short argument. Let $(Z,B)$ be klt with $-(K_Z+B)$ ample. Choose $m\ge2$ such that $-m(K_Z+B)$ is Cartier and very ample, let $G$ be a general member of its linear system, and set $\Gamma=B+\frac1mG$. Then $(Z,\Gamma)$ is klt \cite[Lemma~5.17]{KM} and $K_Z+\Gamma\sim_{\QQ}0$. Set $\Delta_X=q_*\Gamma$. Since $X$ is $\QQ$-factorial, $K_X+\Delta_X$ is $\QQ$-Cartier, and $q^*(K_X+\Delta_X)-(K_Z+\Gamma)$ is a $q$-exceptional $\QQ$-divisor that is numerically trivial over $X$. Applying the negativity lemma \cite[Lemma~3.39]{KM} to this divisor and to its negative shows that it vanishes. Hence $K_Z+\Gamma=q^*(K_X+\Delta_X)$, the pair $(X,\Delta_X)$ is klt, and $K_X+\Delta_X\equiv0$. The divisor $\Delta_X\ge\frac1mq_*G$ is big, since $G$ is ample and $q$ is birational. By Kodaira's lemma there are an ample $\QQ$-divisor $A_X$ and an effective $\QQ$-divisor $E_X$ with $\Delta_X\sim_{\QQ}A_X+E_X$. For a rational number $0<\varepsilon\ll1$ the pair $(X,\Delta_X+\varepsilon E_X)$ is klt, hence so is $(X,\Delta_\varepsilon)$ with $\Delta_\varepsilon=(1-\varepsilon)\Delta_X+\varepsilon E_X\le\Delta_X+\varepsilon E_X$. Finally, $-(K_X+\Delta_\varepsilon)\equiv\varepsilon(\Delta_X-E_X)\equiv\varepsilon A_X$ is ample, so $(X,\Delta_\varepsilon)$ is log Fano.
\end{proof}

\begin{thm}\label{thm-target-reduction}
Let $r\ge d\ge1$. If $X_{d,d}$ is a Mori dream space, then $X_{r,d}$ is a Mori dream space; in particular, $\Cox(X_{r,d})$ is finitely generated. If $X_{d,d}$ is of Fano type, then $X_{r,d}$ is of Fano type and $\Spec\Cox(X_{r,d})$ has log terminal singularities.
\end{thm}
\begin{proof}
Recall that $X_{d,d}$ and $X_{r,d}$ are normal, projective, and $\QQ$-factorial, with finitely generated class groups, by Proposition~\ref{prop-basic-kontsevich-properties}. Assume first that $X_{d,d}$ is a Mori dream space, so that $\Cox(X_{d,d})$ is finitely generated. The variety
$
\widehat Z_{r,d}=\PP(\LL_{r,d})\times X_{d,d}
$
is normal, with class group $\ZZ\oplus\Cl(X_{d,d})$. By the K\"unneth formula on the product of $\PP(\LL_{r,d})$ with the smooth locus of $X_{d,d}$, its Cox ring is obtained from $\Cox(X_{d,d})$ by adjoining the homogeneous coordinates of the projective-space factor, together with the additional grading; in particular it is finitely generated. Apply \cite[Theorem~6]{BGLM} to the action of the reductive group $\PGL(W)$ on $\widehat Z_{r,d}$, to the invariant open subset $F_{r,d}\times X_{d,d}$, and to the good quotient of Lemma~\ref{lem-associated-good-quotient}. It follows that $Z_{r,d}$ has finitely generated class group and finitely generated Cox ring. Since $Z_{r,d}$ is projective and $\QQ$-factorial by Lemma~\ref{lem-relative-space-properties}, it is a Mori dream space in the sense of Definition~\ref{def-mori-dream-space} \cite[Proposition~2.9]{HK}. The morphism $q_{r,d}:Z_{r,d}\to X_{r,d}$ is surjective by Lemma~\ref{lem-relative-space-properties}; hence \cite[Theorem~1.1]{Okawa} implies that $X_{r,d}$ is a Mori dream space, and its Cox ring is finitely generated \cite[Proposition~2.9]{HK}.

Now assume that $X_{d,d}$ is of Fano type. The product $\widehat Z_{r,d}$ is of Fano type: if $(X_{d,d},B)$ is log Fano, then the pullback of $B$ to the product with the smooth Fano variety $\PP(\LL_{r,d})$ is a log Fano boundary. Moreover, $\widehat Z_{r,d}$ is normal, projective, and $\QQ$-factorial, since it has finite quotient singularities, and its class group is finitely generated. Hence $\Cox(\widehat Z_{r,d})$ is finitely generated and its spectrum is of klt type by Proposition~\ref{prop-fano-type-mds}. In particular, $X_{d,d}$ is a Mori dream space, and by the first part of the proof $Z_{r,d}$ is a projective $\QQ$-factorial Mori dream space with finitely generated class group. The second assertion of \cite[Theorem~6]{BGLM} shows that $\Spec\Cox(Z_{r,d})$ is of klt type. Therefore Proposition~\ref{prop-fano-type-mds} implies that $Z_{r,d}$ is of Fano type. Finally, $q_{r,d}$ is birational and $X_{r,d}$ is $\QQ$-factorial, so $X_{r,d}$ is of Fano type by Lemma~\ref{lem-birational-fano-type}. Applying Proposition~\ref{prop-fano-type-mds} once more shows that $\Spec\Cox(X_{r,d})$ has log terminal singularities.
\end{proof}

Theorem~\ref{thm-target-reduction} is Theorem~\ref{thm-introduction-target} of the Introduction. We can now prove Theorem~\ref{thm-introduction-main}.

\begin{thm}\label{thm-main}
For every integer $r\ge1$, the Cox ring $\Cox\bigl(\overline M_{0,0}(\PP^r,4)\bigr)$ is finitely generated and its spectrum has log terminal singularities. More precisely, $\overline M_{0,0}(\PP^r,4)$ is of Fano type.
\end{thm}
\begin{proof}
For $1\le r\le4$, Corollary~\ref{cor-quartic-fano-type} shows that $\overline M_{0,0}(\PP^r,4)$ is of Fano type. For $r>4$, apply Theorem~\ref{thm-target-reduction} with $d=4$ to the variety $X_{4,4}$, which is of Fano type. Since $\overline M_{0,0}(\PP^r,4)$ is normal, projective, and $\QQ$-factorial, with finitely generated class group, Proposition~\ref{prop-fano-type-mds} then gives the Mori dream space property, the finite generation of the Cox ring, and the log terminal singularities of its spectrum.
\end{proof}

\begin{Corollary}\label{cor-main-mds}
For every integer $r\ge1$, the Kontsevich moduli space $\overline M_{0,0}(\PP^r,4)$ is a Mori dream space. In particular, the degree-four case of \cite[Question~3.21]{CCC} has an affirmative answer.
\end{Corollary}
\begin{proof}
This follows immediately from Theorem~\ref{thm-main} and Proposition~\ref{prop-fano-type-mds}.
\end{proof}

\begin{Remark}\label{rem-low-degree}
The same arguments show that $X_{r,d}$ is of Fano type for every $r\ge1$ and $d\le3$. For $d=1$, the space $X_{r,1}$ is a point or the Grassmannian $\Gr(2,r+1)$. Let $d=2$. By Section~\ref{s01}, $-K_{X_{2,2}}=3H+\delta=2H+2T$ lies in the interior of the nef cone generated by $H$ and $T=\frac12(H+\delta)$, so $X_{2,2}$ is Fano and $X_{r,2}$ is of Fano type for every $r\ge2$ by Theorem~\ref{thm-target-reduction}, in accordance with \cite{CCM}; moreover, $X_{1,2}\simeq\PP^2$, a point of $X_{1,2}$ being determined by its branch divisor. Let $d=3$. For $r\ge2$, the canonical classes of the stack and of the coarse space agree, and \eqref{eq-general-canonical} gives $-K_{X_{r,3}}=\frac{2(r+1)}{3}H+\frac{5-r}{3}\Delta_{1,2}$. By the description of the ample cone in degree three given in Section~\ref{s01}, this class is ample if and only if $2\le r\le4$, and it is nef but not ample for $r=5$. In particular, $X_{3,3}$ is Fano, and $X_{r,3}$ is of Fano type for every $r\ge3$ by Theorem~\ref{thm-target-reduction}. Finally, $X_{1,3}$ has Picard number one and the generic stabilizer of $\mathcal X_{1,3}$ is trivial; by \eqref{eq-general-canonical} and the ramification formula of Section~\ref{s01}, $-K_{X_{1,3}}$ is the sum of $\frac43\Delta_{1,2}$ and of an effective divisor, hence it is ample. Since finite quotient singularities are klt, all these Fano varieties are of Fano type.
\end{Remark}

\enlargethispage{2\baselineskip}
\bibliographystyle{alpha}
\bibliography{Biblio}
\end{document}